\documentclass[11pt,a4paper]{article}
\usepackage[T1]{fontenc}
\usepackage{lmodern}
\usepackage{amsmath,amssymb,amsthm}
\usepackage[a4paper,margin=28mm]{geometry}
\usepackage{microtype,enumitem,xcolor}
\definecolor{linkblue}{RGB}{0,0,160}
\usepackage[colorlinks=true,linkcolor=linkblue,citecolor=linkblue,urlcolor=linkblue,bookmarksnumbered=true]{hyperref}
\usepackage{needspace,etoolbox,tikz-cd}
\allowdisplaybreaks[2]
\numberwithin{equation}{section}
\theoremstyle{plain}
\newtheorem{theorem}{Theorem}[section]
\newtheorem{proposition}[theorem]{Proposition}
\newtheorem{lemma}[theorem]{Lemma}
\newtheorem{corollary}[theorem]{Corollary}
\theoremstyle{definition}
\newtheorem{definition}[theorem]{Definition}
\newtheorem{example}[theorem]{Example}
\theoremstyle{remark}
\newtheorem{remark}[theorem]{Remark}
\newtheorem*{unnumberedremark}{Remark}
\pretocmd{\section}{\Needspace{8\baselineskip}}{}{}
\pretocmd{\subsection}{\Needspace{6\baselineskip}}{}{}
\BeforeBeginEnvironment{theorem}{\Needspace{5\baselineskip}}
\BeforeBeginEnvironment{proposition}{\Needspace{4\baselineskip}}
\BeforeBeginEnvironment{definition}{\Needspace{4\baselineskip}}
\BeforeBeginEnvironment{lemma}{\Needspace{4\baselineskip}}
\BeforeBeginEnvironment{corollary}{\Needspace{4\baselineskip}}
\newcommand{\R}{\mathbb R}
\newcommand{\Z}{\mathbb Z}
\newcommand{\N}{\mathbb N}
\newcommand{\pc}{\pi_0^{\mathrm{coarse}}}
\newcommand{\pt}{\{\mathrm{pt}\}}
\newcommand{\G}{\boldsymbol{G}}
\newcommand{\Coarse}{\mathsf{Coarse}}
\newcommand{\PreCoarse}{\mathsf{PreCoarse}}
\newcommand{\id}{\mathrm{id}}
\newcommand{\Aut}{\operatorname{Aut}}
\newcommand{\im}{\operatorname{im}}
\newcommand{\cl}{\approx}
\newcommand{\comp}{\operatorname{comp}}
\newenvironment{aistatement}{\begin{quote}\small
  \noindent\textbf{Use of Artificial Intelligence}\par\smallskip
  \noindent\ignorespaces
}{\par\end{quote}\ignorespacesafterend
}

\ExplSyntaxOn
\NewDocumentEnvironment{acknowledgements}{+b}{\tl_if_blank:nF {#1} {\par\addvspace{9bp}\noindent\textbf{Acknowledgements.}\enspace
    #1\par
  }
}{}
\ExplSyntaxOff

\hypersetup{pdfauthor={Oleg Muravev},pdftitle={Realization of Coarse Groups: Cohomological Methods},pdfsubject={Realization of coarse groups and bounded cohomology}}
\title{Realization of Coarse Groups: Cohomological Methods}
\author{Oleg Muravev\\[0.5ex]
  {\small Instituto de Matemática Pura e Aplicada (IMPA), Rio de Janeiro, Brazil}\\[0.3ex]
  {\small\href{mailto:oleg.muravev@impa.br}{\textcolor{black}{\nolinkurl{oleg.muravev@impa.br}}}}}
\date{December 28, 2026}
\begin{document}
\maketitle
\vspace{-0.8em}
\begin{abstract}
Using the free-group realization criterion of Leitner--Vigolo, we develop an obstruction to the realizability of twisted products with abelian coarse modules in terms of relative coarse bar cohomology. A marking exact sequence separates the obstruction to extending prescribed values on free generators from the absolute cohomology class. For discrete shift coefficients, a cohomological computation yields infinitely many pairwise nonisomorphic nonrealizable twisted products inside a coarsified wreath product. For normed coefficients over a set-group (a group in the classical sense), realizability is detected by the pullback of a degree-three bounded cohomology class along a free presentation. We study how realizability behaves under coarse quotients and pullbacks and classify extensions with Banach coefficients. We also obtain continuum many pairwise nonisomorphic nonrealizable integer central models over finitely generated nonabelian free groups and closed hyperbolic surface groups.
\end{abstract}

\begin{aistatement}
During the preparation of this manuscript, the author used ChatGPT (OpenAI) as an
assistive tool for critical examination of arguments, literature searches, and improvements
to the English language, exposition and LaTeX presentation. The author takes full
responsibility for the mathematical correctness, originality, and final content of the article.
\end{aistatement}

\par\medskip
\begingroup
\fontsize{9}{10}\selectfont
\makeatletter
\patchcmd{\l@section}{1.0em \@plus\p@}{0.10em \@plus\p@}{}{}
\makeatother
\tableofcontents
\endgroup
\clearpage
\section{Introduction}\label{sec:intro}
A coarse group has multiplication, inversion and a unit satisfying the group axioms up to uniformly controlled error. The realization problem asks whether a coarse group is isomorphic in $\Coarse$ to a set-group with controlled operations. The general realization question posed by Leitner--Vigolo is also listed as open by Minasyan--Sisto--Vigolo \cite[Remark~4.5]{MSV} (arXiv v2, April 2026).

\noindent\textbf{Terminology.} Following Leitner and Vigolo \cite[Chapter~1]{LV}, we use the term \emph{set-group} for a group in the classical algebraic sense, that is, a group object in the category of sets. This distinguishes set-groups from group objects in $\Coarse$, which we call coarse groups.

We use the free-group criterion of Leitner--Vigolo \cite[Proposition~11.1.1, arXiv v3]{LV}. By Theorem~\ref{th:freelifting}, realization is equivalent to the existence of a coarse homomorphism from the free set-group $F_G$ with minimal coarse structure to $\G=(G,\mathcal E)$ whose representative fixes every free generator. The pullback coarse structure on the free group realizes $\G$. In particular, realizability passes to targets of coarsely surjective homomorphisms, to retracts, and to finite products (Proposition~\ref{prop:densequotients} and Corollary~\ref{cor:retractproducts}). Our main results address two aspects of the realization problem:
\begin{itemize}[leftmargin=*,nosep]
 \item \emph{Nonrealizability.} We construct pairwise nonisomorphic nonrealizable twisted products (Theorem~\ref{th:combinatorial}) and continuum many pairwise nonisomorphic nonrealizable integer central models (Example~\ref{ex:continuum}).
 \item \emph{Cohomological obstructions.} We separate the obstruction to extending prescribed values on free generators from the absolute coarse bar class and give a criterion for realizability of extensions with normed coefficients in terms of degree-three bounded cohomology (Theorems~\ref{th:relativeextension} and \ref{th:pull}).
\end{itemize}

The pullback construction and the criterion involving free generators are due to Leitner--Vigolo. The bar identities, factor-set formulas, and exact sequences used below are standard tools of homological algebra.

For a product $\boldsymbol{G}\times\boldsymbol{A}$ with multiplication twisted by a coarse $2$-cocycle $f$, prescribing the values on free generators leads to a relative degree-two cohomology class. Theorem~\ref{th:relativeextension} characterizes realizability by the vanishing of this class for some extension of the base coordinate. The base $\boldsymbol{G}$ can be any coarse group and $\boldsymbol{A}$ any abelian coarse $\boldsymbol{G}$-module. The marking exact sequence in Proposition~\ref{prop:markingexact} arises from a standard long exact sequence and separates the obstruction to extending generator values from the absolute class. Proposition~\ref{prop:absoluteobstruction} shows that the marking obstruction vanishes for modules with exact group and action laws over a minimally coarse free set-group, and gives an absolute realization criterion over base set-groups with the minimal coarse structure.

Proposition~\ref{prop:firstcohomology} identifies the coarse bar cohomology groups with trivial integer coefficients with their real-coefficient counterparts in every degree. For coarsified set-groups, first cohomology is the group of controlled real homogeneous quasimorphisms. Subsection~\ref{sec:combinatorial} applies the general obstruction with discrete, non-vector-space coefficients. For the kernel $I_{\Z}$ of the summation map on $\bigoplus_{i\in\Z}\Z$, equipped with the induced $\ell^1$-metric and the shift action, Corollary~\ref{cor:torsionbar} constructs a subgroup $\R/\Z$ of $H^2_{\mathrm{crs}}(\boldsymbol{Z}_{\min};\boldsymbol{I}_{\Z})$, where $\boldsymbol{I}_{\Z}$ denotes the resulting additive coarse group. Theorem~\ref{th:combinatorial} turns its nonzero classes into nonrealizable coarse groups, and Corollary~\ref{cor:combinatorialdistinct} distinguishes those associated to rational parameters with distinct reduced denominators. They have a description in the wreath product $\Z\wr\Z$, with multiplication corrected by at most one generator. This uses a long exact sequence of coarse bar cohomology and finite cyclic groups, rather than normed coefficient spaces or bounded real cohomology.

Section~\ref{sec:complex} develops the comparison with bounded cohomology for normed coefficients, where the marking obstruction vanishes. For a base set-group $G$ with minimal coarse structure and a normed $G$-module $V$, a quasi-$2$-cocycle $f:G^2\to V$ defines the coarse extension $\boldsymbol{G}_{\min}\times_f\boldsymbol{V}$. The isomorphisms in Proposition~\ref{prop:relativecomparison} identify the image of the relative class with the pullback of $[\delta f]_b$. For every free presentation $\pi:F_S\twoheadrightarrow G$, Theorem~\ref{th:pull} gives
\[
 \boldsymbol{G}_{\min}\times_f\boldsymbol{V}\text{ is realizable}\quad\Longleftrightarrow\quad \pi^*[\delta f]_b=0.
\]
Proposition~\ref{prop:extensionpullback} shows that realizability is preserved under pullback along arbitrary base homomorphisms. Conversely, realizability of a pullback along a surjective base homomorphism implies realizability of the original extension. When the base and module must be preserved, bounded correction of $f$ to an ordinary $2$-cocycle is equivalent to $[\delta f]_b=0$ on $G$ itself. Theorem~\ref{th:class} classifies the models using $H^2_{\mathrm{crs}}(\boldsymbol{G}_{\min};\boldsymbol{V})$, which also records the ordinary cohomology contribution. Example~\ref{ex:continuum} applies this classification to integer central models over free and surface groups.

These examples illustrate the two absolute cohomological obstructions. For the nonrealizable models $\boldsymbol{X}_r$, the absolute coarse bar class remains nonzero after pullback along the admissible base homomorphism from the free group. For the nonrealizable central models over finitely generated nonabelian free groups in Example~\ref{ex:continuum}, the degree-three bounded class already obstructs realization on a free base.

\subsection{Cohomological framework}
The coarse bar cohomology used here is defined from
\[
 C^n_{\mathrm{crs}}(\G;\boldsymbol{A})=\operatorname{Mor}_{\mathrm{Crs}}(\G^n,\boldsymbol{A})
\]
with the bar differential (Section~\ref{sec:intrinsic}). With minimal coarse structures on both the group and the coefficients, this complex recovers ordinary group cohomology. Giving a normed coefficient module its metric coarse structure recovers the quotient of ordinary cochains by bounded cochains when the parameter group has the minimal structure. Section~\ref{sec:coarsecohomcomparison} compares this construction with the theories of Roe and Margolis. The term coarse bar cohomology emphasizes that the invariant belongs to a group object with a coarse module, rather than to its underlying coarse space alone. The notation $H^n_{\mathrm{crs}}$ is retained throughout. When the base is a set-group with the minimal coarse structure and the normed module has its metric coarse structure, the cohomology of this complex agrees with the cohomology relative to the bounded subcomplex, $H^\bullet_{/b}$, studied by Kawasaki--Kimura--Maruyama--Matsushita--Mimura \cite{KKMMM}. Their two-part work on coarse kernels and stable mixed commutator length \cite{KKMMMcoarseI,KKMMMcoarseII} gives a further connection between coarse groups and quasimorphisms. Here the intrinsic complex allows arbitrary coarse group objects and coarse modules; Proposition~\ref{prop:admissible} gives a coefficient exactness criterion.

The setting differs from bounded-extension problems with prescribed outer action as in Heuer's work \cite{Heuer}: our starting point is a specified coarse group multiplication. The relative and degree-three obstructions below reflect that choice.

\section{Coarse spaces and coarse groups}\label{sec:prelim}
We recall the conventions of Roe \cite[Chapter~2]{RoeLectures} and Leitner--Vigolo \cite[Chapters~2, 4 and 5 and Appendix~A.6]{LV}. In particular, we use the category of coarse spaces of Leitner--Vigolo, whose morphisms are closeness classes of controlled maps, without a properness requirement. This choice is essential for forming group objects.

\subsection{Coarse structures and controlled maps}
\begin{definition}[{Coarse spaces; \cite[Chapter~2]{RoeLectures}, \cite[Definition~2.2.1]{LV}}]
A \emph{coarse structure} on a set $X$ is a family $\mathcal E_X\subseteq\mathcal P(X\times X)$ of subsets, called \emph{entourages} (or controlled sets), satisfying the following conditions:
\begin{enumerate}[label=\textup{(\roman*)},leftmargin=*]
\item The diagonal $\Delta_X=\{(x,x):x\in X\}$ belongs to $\mathcal E_X$.
\item If $E\in\mathcal E_X$ and $D\subseteq E$, then $D\in\mathcal E_X$.
\item If $E,F\in\mathcal E_X$, then $E\cup F\in\mathcal E_X$.
\item If $E\in\mathcal E_X$, then $E^{\mathrm{op}}=\{(y,x):(x,y)\in E\}$ belongs to $\mathcal E_X$.
\item If $E,F\in\mathcal E_X$, then
\[
 E\circ F=\{(x,z):\text{there exists }y\in X\text{ with }(x,y)\in E,\ (y,z)\in F\}
 \in\mathcal E_X.
\]
\end{enumerate}
A \emph{coarse space} is a pair $\boldsymbol{X}=(X,\mathcal E_X)$, where $X$ is its underlying set. Following \cite[Convention~2.5.4]{LV}, we use bold symbols for coarse spaces and coarse maps and ordinary symbols for their underlying sets and representative functions, respectively. A subset $B\subseteq X$ is bounded if $B\times B\in\mathcal E_X$. For an entourage $E$ and $A\subseteq X$, write $E(A)=\{x:(x,a)\in E\text{ for some }a\in A\}$. Write $x\sim_c y$ if $(x,y)\in E$ for some entourage $E$. The component set is $\pc(\boldsymbol X)=X/{\sim_c}$; the space is coarsely connected if this set is a singleton.
\end{definition}

For a metric or extended metric $d$ (which may take the value $+\infty$), the associated coarse structure (\cite[Chapter~2]{RoeLectures}, \cite[\S2.2]{LV}) is
\[
 \mathcal E_d=\{E\subseteq X^2:\ \sup_{(x,y)\in E}d(x,y)<\infty\}.
\]
Its coarse components are the finite-distance components. Write $\boldsymbol{X}_{\min}$ for the minimally coarse space $(X,\mathcal E_{\min})$, $\mathcal E_{\min}=\mathcal P(\Delta_X)$; the maximal coarse structure is $\mathcal P(X^2)$. The induced structure on a subset $Y\subseteq X$ consists of the intersections $E\cap Y^2$ with $E\in\mathcal E_X$.

\begin{definition}[{Controlled maps and closeness; \cite[\S2.4]{LV}}]
Let $(X,\mathcal E_X)$ and $(Y,\mathcal E_Y)$ be coarse spaces. A function $u:X\to Y$ is \emph{controlled} (bornologous in the terminology of Roe) if
\[
 (u\times u)(E)\in\mathcal E_Y\qquad(E\in\mathcal E_X).
\]
Two controlled maps $u,v:X\to Y$ are \emph{close}, written $u\cl v$, if
\[
 \{(u(x),v(x)):x\in X\}\in\mathcal E_Y.
\]
A function is coarsely proper if inverse images of bounded sets are bounded. A controlled map is a coarse embedding if it also reflects entourages: $(u\times u)(D)\in\mathcal E_Y$ implies $D\in\mathcal E_X$ for $D\subseteq X^2$. A subset $A\subseteq Y$ is coarsely dense if there is $F\in\mathcal E_Y$ such that for every $y\in Y$ some $a\in A$ satisfies $(y,a)\in F$. A map is coarsely surjective if its image is coarsely dense.
\end{definition}
For metric coarse structures, control means that for every finite $R$ there is a finite $S$ with $d_X(x,x')\le R$ implying $d_Y(u(x),u(x'))\le S$. Closeness means $\sup_x d_Y(u(x),v(x))<\infty$. In particular, any function from a minimally coarse space is controlled, and maps into a minimally coarse space are close only when they are equal.

\subsection{The categories \texorpdfstring{$\PreCoarse$ and $\Coarse$}{PreCoarse and Coarse}}
\begin{definition}[{\cite[Definitions~2.5.1, 2.5.3 and A.6.1]{LV}}]
The objects of both $\PreCoarse$ and $\Coarse$ are coarse spaces. In $\PreCoarse$ the morphisms are controlled functions, with ordinary composition. In $\Coarse$ they are equivalence classes of controlled functions under closeness:
\[
 \operatorname{Mor}_{\mathrm{Crs}}(\boldsymbol{X},\boldsymbol{Y})=
 \operatorname{Mor}_{\mathrm{PreCrs}}((X,\mathcal E_X),(Y,\mathcal E_Y))/{\approx}.
\]
Here $\operatorname{Mor}_{\mathrm{Crs}}$ denotes the set of coarse maps. The quotient functor $\PreCoarse\to\Coarse$ is the identity on objects and sends a controlled function $u$ to the coarse map $\boldsymbol{u}=[u]$.
\end{definition}
Closeness is compatible with precomposition and controlled postcomposition (\cite[Definition~2.4.4 and its discussion]{LV}), so composition $[v][u]=[v\circ u]$ is well defined. In particular, the quotient functor identifies close functions, not the underlying points of a space. The assignment $\boldsymbol{X}\mapsto X$ extends to the usual forgetful functor $\PreCoarse\to\mathsf{Set}$, but not to a forgetful functor on $\Coarse$ sending a closeness class to its representative function: different representatives can be different functions. For example, on $\Z$ with its usual metric, the translation $n\mapsto n+1$ and the identity are distinct morphisms in $\PreCoarse$ but the same morphism in $\Coarse$.

A \emph{coarse equivalence} (\cite[\S2.4]{LV}) is a controlled map $u:X\to Y$ admitting a controlled map $v:Y\to X$ such that $vu\cl\id_X$ and $uv\cl\id_Y$. Such maps are automatically coarsely proper. These are exactly the representatives of isomorphisms in $\Coarse$, or equivalently the coarse embeddings with coarsely dense image \cite[\S2.4]{LV}. They need not be isomorphisms in $\PreCoarse$: for instance, the inclusion $\Z\hookrightarrow\R$ is a coarse equivalence but is not bijective.

We do not require morphisms in either category to be coarsely proper. This differs from Roe's convention that a coarse map is a proper bornologous function (see \cite[Chapter~2]{RoeLectures} and \cite[Remark~2.5.2]{LV}). Dropping properness ensures that coordinate projections and maps to a point are morphisms, which allows us to form group objects using categorical products.

Both categories have the singleton $\pt$ as a terminal object and have finite products. The product $\boldsymbol X\times\boldsymbol Y$ has underlying set $X\times Y$ and coarse structure generated by the entourages
\[
 E\otimes F=\{((x,y),(x',y')):(x,x')\in E,\ (y,y')\in F\},
\]
where $E\in\mathcal E_X$ and $F\in\mathcal E_Y$. Equivalently, a relation $D\subseteq(X\times Y)^2$ is an entourage if both coordinate projections $(\pi_X\times\pi_X)(D)$ and $(\pi_Y\times\pi_Y)(D)$ are entourages.
In particular, products of minimally coarse spaces have the minimal coarse structure. The quotient functor preserves these products; the product universal property for closeness classes follows from coordinatewise control and closeness \cite[\S2.6]{LV}. Thus it takes group objects in $\PreCoarse$ to group objects in $\Coarse$.

\subsection{Group objects and realization}
\begin{definition}[{\cite[Definitions~4.1.1 and 4.2.1]{LV}}]
A \emph{coarse group} is a group object in $\Coarse$: a coarse space $\G$ with morphisms
\[
 [\ast]:\G\times\G\to\G,\qquad [e]:\pt\to\G,\qquad
 [(-)^{-1}]:\G\to\G
\]
(multiplication, unit and inversion), such that the following diagrams commute in $\Coarse$. We use $!:\G\to\pt$ for the unique morphism and identify $\pt\times\G$ and $\G\times\pt$ with $\G$ when appropriate.
\medskip

\noindent\textit{Associativity:}
\[
\begin{tikzcd}[column sep=large,row sep=large]
 \G^3 \arrow[r,"{[\ast]\times\id}"] \arrow[d,"{\id\times[\ast]}"'] & \G^2 \arrow[d,"{[\ast]}"]\\
 \G^2 \arrow[r,"{[\ast]}"'] & \G
\end{tikzcd}
\]
\noindent\textit{Left and right unit:}
\[
\begin{tikzcd}[column sep=large,row sep=large]
 \pt\times\G \arrow[r,"{[e]\times\id}"] \arrow[dr,"\pi_2"'] & \G^2 \arrow[d,"{[\ast]}"] & \G\times\pt \arrow[l,"{\id\times[e]}"'] \arrow[dl,"\pi_1"]\\
 & \G &
\end{tikzcd}
\]
\noindent\textit{Left and right inverse:}
\[
\begin{tikzcd}[column sep=large,row sep=large]
 \G \arrow[r,"{([(-)^{-1}],\id)}"] \arrow[d,"{!}"'] & \G^2 \arrow[d,"{[\ast]}"] & \G \arrow[l,"{(\id,[(-)^{-1}])}"'] \arrow[d,"{!}"]\\
 \pt \arrow[r,"{[e]}"'] & \G & \pt \arrow[l,"{[e]}"]
\end{tikzcd}
\]
The group is abelian if $[\ast]\circ\tau=[\ast]$, where $\tau:\G^2\to\G^2$ exchanges the factors.
\end{definition}
In the diagrams, commutativity is equality of morphisms in $\Coarse$, not equality of representative functions. Choose controlled representatives of the operations, writing $g\ast h$, $e$ and $g^{-1}$ for their values. The diagrams then express the uniform closeness relations
\begin{align*}
 (g\ast h)\ast k &\cl g\ast(h\ast k),\\
 e\ast g &\cl g\cl g\ast e,\\
 g^{-1}\ast g &\cl e\cl g\ast g^{-1}.
\end{align*}
Each relation is controlled on the entire relevant product, not merely for each fixed tuple. For instance, with a metric coarse structure, associativity requires one finite bound on $d((g\ast h)\ast k,g\ast(h\ast k))$ for all triples. The abelian condition means $g\ast h\cl h\ast g$ uniformly. We omit boldface for structural morphisms in formulas written in element notation.

\begin{definition}[{Coarse homomorphisms and realization; \cite[\S5.1 and \S11.1]{LV}}]
A \emph{coarse homomorphism} $\boldsymbol{u}:\G\to\boldsymbol{H}$ is a morphism of group objects. Write $\operatorname{Hom}_{\mathrm{Crs}}(\G,\boldsymbol H)$ for the set of coarse homomorphisms. In particular, the multiplication diagram
\[
\begin{tikzcd}[column sep=large,row sep=large]
 \G^2 \arrow[r,"{[\ast_G]}"] \arrow[d,"\boldsymbol{u}\times\boldsymbol{u}"'] & \G \arrow[d,"\boldsymbol{u}"]\\
 \boldsymbol{H}^2 \arrow[r,"{[\ast_H]}"'] & \boldsymbol{H}
\end{tikzcd}
\]
commutes in $\Coarse$; this condition already implies preservation of the unit and inverse, by the group identities (\cite[\S5.1]{LV}). A coarse group is \emph{realizable} if it is isomorphic as a group object in $\Coarse$ to the image $\boldsymbol{H}$ of a group object in $\PreCoarse$, with underlying set-group $H$.
\end{definition}
A group object in $\PreCoarse$ is precisely a set-group equipped with a coarse structure for which multiplication and inversion are controlled: the same diagrams commute as literal equalities of functions. Such groups are called coarsified set-groups by Leitner--Vigolo (\cite[\S4.2 and Chapter~11]{LV}). For example, a group with a bi-invariant metric has controlled multiplication and inversion. The realization question asks whether an arbitrary group object in $\Coarse$ is isomorphic to the image of one in $\PreCoarse$, not whether the original chosen representatives satisfy the group axioms exactly. As in \cite[\S4.2]{LV}, $G$ denotes the underlying set of $\G=(G,\mathcal E)$. In particular, the underlying set $G$ need not carry an exact group law. We use multiplicative notation for set-groups and additive notation for abelian coefficients.

The coarse components of $\G$ form a set-group $\pc(\G)$, naturally identified with $\operatorname{Mor}_{\mathrm{Crs}}(\pt,\G)$. The component map $q:G\to\pc(\G)$ induces a coarse homomorphism $[q]:\G\to(\pc(\G),\mathcal E_{\min})$ \cite[Remark~4.2.3 and Lemma~7.3.1]{LV}. For every set-group $K$ it induces a natural bijection
\[
 \operatorname{Hom}_{\mathrm{Crs}}(\G,(K,\mathcal E_{\min}))\cong
 \operatorname{Hom}(\pc(\G),K),
\]
since controlled maps to minimally coarse spaces are constant on each coarse component and closeness there is equality.

\subsection{The free-group realization criterion}\label{sec:freeparameters}
For a set $S$, denote by $F_S$ the free set-group generated by $S$, and identify each $s\in S$ with the corresponding one-letter word in $F_S$, as in \cite[\S11.1]{LV}. As above, $\boldsymbol{S}_{\min}=(S,\mathcal E_{\min})$.

\begin{lemma}[{Pullback realization; cf.~\cite[Lemma~5.2.5 and Corollary~5.2.6]{LV}}]\label{lem:inducedstructure}
Let $H$ be a set-group and let $\boldsymbol{p}:\boldsymbol{H}_{\min}\to\G$ be a coarsely surjective homomorphism. For a representative $p:H\to G$, give $H$ the pullback coarse structure
\begin{equation}\label{lift:pullbackstructure}
 \mathcal E_p=\{E\subseteq H^2:(p\times p)(E)\in\mathcal E_G\}.
\end{equation}
Then $H$ has controlled group operations, and $p$ realizes $\G$.
\end{lemma}
\begin{proof}
This is the pullback construction of \cite[Lemma~5.2.5 and Corollary~5.2.6]{LV} applied to the homomorphism from $\boldsymbol{H}_{\min}$. The induced map is a coarse embedding by definition of \eqref{lift:pullbackstructure}, and is therefore a coarse equivalence by coarse surjectivity.
\end{proof}

\begin{theorem}[{Leitner--Vigolo, \cite[Proposition~11.1.1, arXiv v3]{LV}}]\label{th:freelifting}
Let $\G=(G,\mathcal E)$ be a coarse group. Then $\G$ is realizable if and only if there exists a coarse homomorphism $\boldsymbol{p}:\boldsymbol{F}_{G,\min}\to\G$ with a representative $p$ satisfying $p(g)=g$ for every $g\in G$.
\end{theorem}

We use this criterion without repeating its proof. The realizing coarse structure on $F_G$ is the pullback structure in \eqref{lift:pullbackstructure}. The condition on generators may equivalently hold up to closeness: a representative can then be changed on the one-letter words to obtain the prescribed values exactly.

\subsection{Elementary functorial properties of realizability}\label{sec:functoriality}
The pullback construction of Lemma~\ref{lem:inducedstructure} also describes the behavior of realizability under coarse homomorphisms. In what follows, a morphism has coarsely dense image if a representative does; this condition is independent of the representative.

\begin{proposition}\label{prop:densequotients}
Let $\boldsymbol{q}:\G\to\boldsymbol{H}$ be a coarse homomorphism with coarsely dense image. If $\G$ is realizable, then $\boldsymbol{H}$ is realizable. Equivalently, if $\boldsymbol{H}$ is nonrealizable, then so is $\G$.
\end{proposition}
\begin{proof}
Choose a set-group $L$ with controlled group operations and a coarse group isomorphism $\boldsymbol{p}:\boldsymbol{L}\to\G$. A representative of $\boldsymbol{q}\boldsymbol{p}$ has coarsely dense image in $\boldsymbol{H}$ and preserves multiplication up to a single entourage on $L^2$. Apply Lemma~\ref{lem:inducedstructure} to $\boldsymbol{q}\boldsymbol{p}$ with $L$ given the minimal coarse structure, and equip $L$ with the resulting pullback structure.
\end{proof}

\begin{corollary}\label{cor:retractproducts}
Realizability is preserved under retracts in the category of coarse groups. A finite product of coarse groups is realizable if and only if every factor is realizable.
\end{corollary}
\begin{proof}
If $\boldsymbol{r}:\boldsymbol{H}\to\G$ and $\boldsymbol{i}:\G\to\boldsymbol{H}$ satisfy $\boldsymbol{r}\boldsymbol{i}=\id_{\G}$ in $\Coarse$, then $\boldsymbol{r}$ has coarsely dense image, so Proposition~\ref{prop:densequotients} applies. Every factor of a finite product is a retract, using the unit in the other factors. Conversely, take the product of realizing coarsified set-groups with the product coarse structure; their operations are controlled and the product of the realizing isomorphisms is an isomorphism of coarse groups. The empty product is the trivial group.
\end{proof}

Proposition~\ref{prop:densequotients} requires the image to be coarsely dense; we make no assertion here about arbitrary categorical epimorphisms.

\section{Relative coarse bar cohomology and realizability}\label{sec:lifting}
\subsection{The intrinsic bar complex of a coarse group}\label{sec:intrinsic}
To express the extension condition in cohomology, we use the group operations as morphisms in $\Coarse$. Throughout this subsection $\G$ is an arbitrary coarse group.

\begin{definition}\label{def:coarsemodule}
A \emph{coarse $\G$-module} is an abelian group object $\boldsymbol{A}$ in $\Coarse$, equipped with a coarse action $\boldsymbol\alpha=[\alpha]:\G\times\boldsymbol{A}\to\boldsymbol{A}$ that preserves addition and zero. A coarse action satisfies the action and unit identities in $\Coarse$ (\cite[Definition~6.1.1]{LV}); for a controlled representative $\alpha:G\times A\to A$ this means $\alpha(g\ast h,a)\approx\alpha(g,\alpha(h,a))$ and $\alpha(e,a)\approx a$ uniformly on the corresponding products. Preservation of addition and zero means that the identities
\[
\alpha(g,a+a')=\alpha(g,a)+\alpha(g,a'),\qquad
\alpha(g,0)=0
\]
hold as equalities of morphisms on the corresponding products in $\Coarse$ (equivalently, up to uniform closeness for the representatives). Define
\begin{equation}\label{crs:cochains}
C^n_{\mathrm{crs}}(\G;\boldsymbol{A})
=\operatorname{Mor}_{\mathrm{Crs}}(\G^n,\boldsymbol{A}),\qquad n\ge0,
\end{equation}
where $\G^0=\pt$ is the terminal object. The group structure of $\boldsymbol{A}$ induces a group structure on this set of morphisms by \cite[Lemma~4.1.3, arXiv v3]{LV}. It is abelian because addition in $\boldsymbol{A}$ is commutative.
\end{definition}

Write $g\cdot a$ for the action and use $g\ast h$ for coarse multiplication, as above. For cochains we retain the usual unbolded cohomological notation, even when the cochain is a coarse morphism; when values are written pointwise, a controlled representative is understood. The brackets $[f]_{\mathrm{crs}}$ denote a cohomology class rather than merely a closeness class. Define $\delta$ by the inhomogeneous bar formula (cf.~\cite[\S1.7]{Frigerio})
\begin{align*}
(\delta f)(g_1,\ldots,g_{n+1})
={}&g_1\cdot f(g_2,\ldots,g_{n+1})\\
&+\sum_{j=1}^n(-1)^j f(g_1,\ldots,g_j\ast g_{j+1},\ldots,g_{n+1})\\
&+(-1)^{n+1}f(g_1,\ldots,g_n).
\end{align*}
In degree zero this reads $(\delta a)(g)=g\cdot a-a$. The terms denote compositions of morphisms in $\Coarse$. For example, when $f:\G^2\to\boldsymbol{A}$ denotes a coarse cochain, the term with $j=1$ inside the sum is $-f\circ([\ast]\times\id_{\G})$. The resulting morphism is independent of the chosen controlled representatives.

\begin{proposition}[{Formal bar construction; cf.~\cite[\S1.7]{Frigerio}}]\label{th:intrinsic}
The bar differential defines a cochain complex of abelian groups. As usual, write
\[
Z^n_{\mathrm{crs}}(\G;\boldsymbol{A})=\ker\delta_n\quad(n\ge0),\qquad
B^n_{\mathrm{crs}}(\G;\boldsymbol{A})=\im\delta_{n-1}\quad(n\ge1),
\]
with $B^0_{\mathrm{crs}}(\G;\boldsymbol{A})=0$. The \emph{coarse bar cohomology} of $\G$ with coefficients in $\boldsymbol{A}$ is
\[
H^n_{\mathrm{crs}}(\G;\boldsymbol{A})=
\frac{Z^n_{\mathrm{crs}}(\G;\boldsymbol{A})}{B^n_{\mathrm{crs}}(\G;\boldsymbol{A})}.
\]
The complex is covariant in equivariant homomorphisms of coarse modules. A coarse homomorphism $\boldsymbol{u}:\boldsymbol{H}\to\G$ induces a pullback cochain map
\[
\boldsymbol{u}^*:C^\bullet_{\mathrm{crs}}(\G;\boldsymbol{A})
\longrightarrow C^\bullet_{\mathrm{crs}}(\boldsymbol{H};\boldsymbol{A}),
\]
where $\boldsymbol{A}$ is regarded as a coarse $\boldsymbol{H}$-module via $h\cdot a=u(h)\cdot a$. In particular, an isomorphism of coarse groups induces an isomorphism of complexes with the transported coefficients. The construction is independent of all controlled representatives.
\end{proposition}
\begin{proof}
The standard bar identities \cite[\S1.7]{Frigerio} (cf. \cite[\S\S6.5 and 8.1]{Weibel}) are identities of composites involving multiplication, the action and projections. They therefore hold for group objects in any category with finite products and, in particular, in $\Coarse$. Applying $\operatorname{Mor}_{\mathrm{Crs}}(-,\boldsymbol{A})$ with the action term gives the usual cosimplicial coface identities; their alternating sum squares to zero. Equivariant postcomposition and homomorphic pullback commute with the cofaces.
\end{proof}

Write $\boldsymbol{R}$ and $\boldsymbol{Z}$ for the additive coarse groups with their usual metric coarse structures, endowed here with trivial actions.

\begin{proposition}[First coarse bar cohomology and quasimorphisms]\label{prop:firstcohomology}
\begin{enumerate}[label=\textup{(\roman*)},leftmargin=*]
\item For any coarse group $\G$, the inclusion $\Z\hookrightarrow\R$ induces isomorphisms
\[
 H^n_{\mathrm{crs}}(\G;\boldsymbol{Z})
 \cong H^n_{\mathrm{crs}}(\G;\boldsymbol{R}),\qquad n\ge0.
\]
\item If $G$ is a set-group equipped with a coarse structure for which multiplication and inversion are controlled, then both first cohomology groups are naturally isomorphic to the additive group of controlled real homogeneous quasimorphisms on $G$. If $G$ is abelian, these are precisely the controlled homomorphisms $G\to\R$. For the minimal coarse structure every such map is automatically controlled. In particular,
\[
 \R\xrightarrow{\ \cong\ }H^1_{\mathrm{crs}}(\boldsymbol{Z}_{\min};\boldsymbol{Z}),
 \qquad r\longmapsto[\boldsymbol{q}_r],\qquad q_r(n)=\lfloor rn\rfloor,
\]
where $\lfloor a\rfloor$ denotes the greatest integer not exceeding $a$.
\end{enumerate}
\end{proposition}
\begin{proof}
\textup{(i)} The inclusion $\Z\hookrightarrow\R$ and the rounding map $x\mapsto\lfloor x\rfloor$ are controlled and mutually inverse up to closeness. The rounding map is additive up to a uniformly bounded error, so these maps give inverse isomorphisms of abelian group objects in $\Coarse$. Since both actions are trivial, they are equivariant. By Proposition~\ref{th:intrinsic}, they induce inverse isomorphisms of the coarse bar complexes and hence of their cohomology in every degree.

\textup{(ii)} The $1$-coboundaries vanish because the action is trivial. By the bar formula, a controlled function $q:G\to\R$ represents a $1$-cocycle precisely when
\[
 \sup_{g,h\in G}|q(g)+q(h)-q(gh)|<\infty.
\]
Thus the first coarse bar cohomology with real coefficients consists of controlled quasimorphisms modulo bounded differences. By standard homogenization (cf.~\cite[Proposition~5.1.9, arXiv v3]{LV}), every real quasimorphism $q$ is at bounded distance from a homogeneous quasimorphism
\[
 \widehat q(g)=\lim_{k\to\infty}\frac{q(g^k)}{k}.
\]
If $q$ is controlled, then $\widehat q$ is also controlled, since it is close to $q$. This representative is unique: if two homogeneous quasimorphisms differ by a bounded function, evaluating their difference on $g^k$ and dividing by $k$ shows that their values at $g$ agree. Homogenization is additive and commutes with pullback by controlled group homomorphisms, giving the asserted natural identification. Part~\textup{(i)} gives the corresponding identification for integer coefficients.

If $G$ is abelian, let $D$ be a defect bound for a homogeneous quasimorphism $\widehat q$. Since $(gh)^k=g^kh^k$, for every positive integer $k$ we have
\begin{align*}
 k|\widehat q(gh)-\widehat q(g)-\widehat q(h)|
 &=|\widehat q(g^kh^k)-\widehat q(g^k)-\widehat q(h^k)|\\
 &\le D.
\end{align*}
Dividing by $k$ and letting $k\to\infty$ shows that $\widehat q(gh)=\widehat q(g)+\widehat q(h)$. Conversely, every controlled homomorphism is a controlled homogeneous quasimorphism. For a minimal coarse structure every function on $G$ is controlled. In particular every class for $\boldsymbol{Z}_{\min}$ is represented over $\R$ by the homomorphism $n\mapsto rn$ for a unique $r\in\R$. Rounding it down gives the stated representative $q_r$ over $\Z$.
\end{proof}

\subsection{Exact sequences of coefficients}\label{sec:admissible}
For an arbitrary coarse group $\G$, exactness of an underlying sequence of set-groups is not by itself an exactness condition for the intrinsic bar complex. We use the following sufficient condition, expressed entirely in the category of coarse spaces.
\begin{definition}\label{def:admissible}
A sequence of equivariant homomorphisms of abelian coarse $\G$-modules
\[
 0\longrightarrow\boldsymbol{A}\xrightarrow{i}\boldsymbol{B}\xrightarrow{p}\boldsymbol{D}\longrightarrow0
\]
is called \emph{admissible} if $pi=0$ and there are coarse maps $s:\boldsymbol{D}\to\boldsymbol{B}$ and $r:\boldsymbol{B}\to\boldsymbol{A}$ satisfying
\[
 ps=\id,\qquad ri=\id,\qquad s(0)=0,\qquad ir=\id-sp.
\]
Neither $r$ nor $s$ is required to be additive or equivariant. The difference in the last identity is formed using the abelian group object $\boldsymbol{B}$.
\end{definition}
\begin{proposition}[Coefficient exact sequence]\label{prop:admissible}
An admissible sequence induces a natural short exact sequence of coarse bar complexes, and hence a long exact sequence
\[
\cdots\to H^n_{\mathrm{crs}}(\G;\boldsymbol{A})\to H^n_{\mathrm{crs}}(\G;\boldsymbol{B})
\to H^n_{\mathrm{crs}}(\G;\boldsymbol{D})\xrightarrow{\partial}H^{n+1}_{\mathrm{crs}}(\G;\boldsymbol{A})\to\cdots .
\]
If $c$ is a cocycle with values in $\boldsymbol{D}$, choose a cochain $b$ with $pb=c$. Then $\partial[c]=[a]$, where $ia=\delta b$.
\end{proposition}
\begin{proof}
For every coarse space $\boldsymbol{X}$, postcomposition by $i$ is injective on $\operatorname{Mor}_{\mathrm{Crs}}(\boldsymbol{X},\boldsymbol{A})$, since it has the left inverse given by postcomposition by $r$. Postcomposition by $p$ is onto, with a set-theoretic section induced by $s$. If $pb=0$, then $b=irb$, giving exactness in the middle. The maps induced by $i,p$ are additive and commute with the bar differential by equivariance. Apply this argument to $\boldsymbol{X}=\G^n$ for each $n$, and use the long exact sequence of a short exact sequence of complexes \cite[Theorem~1.3.1]{Weibel}. In the formula for the connecting map, $a$ exists by exactness, is unique by injectivity, and is a cocycle because $i\delta a=\delta^2b=0$. Naturality is the ordinary naturality of this construction and does not depend on a choice of sections.
\end{proof}
\begin{corollary}\label{cor:splitcoeff}
Suppose that $0\to A\xrightarrow{i} B\xrightarrow{p}D\to0$ is an exact sequence of abelian set-groups with controlled group operations, with $i,p$ controlled and the action maps controlled and equivariant. If $i$ reflects entourages and $p$ has a controlled set-theoretic section $s$, the induced sequence is admissible. In particular this applies to a short exact sequence of isometric normed modules with an induced norm on the kernel and a controlled section of the quotient map.
\end{corollary}
\begin{proof}
Define $r(b)=i^{-1}(b-s(p(b)))$. The map inside $i^{-1}$ is controlled and takes values in $i(A)$; reflection of entourages implies that $r$ is controlled. The section can be chosen to satisfy $s(0)=0$, by translating it by $-s(0)$. The identities of Definition~\ref{def:admissible} now hold on representatives.
\end{proof}

\subsection{Relative coarse bar cohomology}\label{sec:marked}
Let $S$ be a set, identify it with the subset of free generators in $F_S$, and write $\boldsymbol{F}_{S,\min}=(F_S,\mathcal E_{\min})$. Let $\boldsymbol{A}$ be a coarse $\boldsymbol{F}_{S,\min}$-module. The restriction homomorphism
\[
 r:C^1_{\mathrm{crs}}(\boldsymbol{F}_{S,\min};\boldsymbol{A})
 \longrightarrow\operatorname{Mor}_{\mathrm{Crs}}(\boldsymbol{S}_{\min},\boldsymbol{A}),
 \qquad r(t)=t|_S
\]
is onto: every representative of a prescribed map $\eta:\boldsymbol{S}_{\min}\to\boldsymbol{A}$ extends as a function on $F_S$, and every such function is controlled.

The free-group realization criterion of Theorem~\ref{th:freelifting} requires not merely a coarse homomorphism from a free group, but one with prescribed values on its free generators. To express this additional requirement cohomologically, we must distinguish arbitrary corrections of a cochain from corrections that preserve its restriction to the generators.

If $r(t)=\eta$, a corrected cochain $t-b$ has the same restriction precisely when $b\in\ker r$. In particular, extending $\eta$ to a $1$-cocycle amounts to solving $\delta b=\delta t$ with $b\in\ker r$. Although $\delta t$ is always an absolute coboundary, it need not admit a primitive vanishing on the generators. This motivates the relative complex: we restrict the allowable degree-one primitives without changing the degree-two cocycles.

\begin{definition}[Relative coarse bar complex]\label{def:relativecomplex}
The relative coarse bar complex of the marked free group $F_S$ with coefficients in $\boldsymbol{A}$ is the subcomplex of $C^\bullet_{\mathrm{crs}}(\boldsymbol{F}_{S,\min};\boldsymbol{A})$ given by
\[
 C_{\mathrm{rel}}^n(\boldsymbol{F}_{S,\min};\boldsymbol{A})=
 \begin{cases}
 0,& n=0,\\
 \ker r,& n=1,\\
 C^n_{\mathrm{crs}}(\boldsymbol{F}_{S,\min};\boldsymbol{A}),& n\ge2.
 \end{cases}
\]
The differential is the restriction of the bar differential. We take degree zero to be zero so that there are no relative $1$-coboundaries. In particular,
\[
 H_{\mathrm{rel}}^2(\boldsymbol{F}_{S,\min};\boldsymbol{A})=
 \frac{Z^2_{\mathrm{crs}}(\boldsymbol{F}_{S,\min};\boldsymbol{A})}{\delta(\ker r)}.
\]
In general, write $H_{\mathrm{rel}}^n(\boldsymbol{F}_{S,\min};\boldsymbol{A})=H^n(C_{\mathrm{rel}}^\bullet(\boldsymbol{F}_{S,\min};\boldsymbol{A}))$ and $[c]_{\mathrm{rel}}$ for a relative cohomology class. Throughout, $F_S$ is regarded as a free group with its distinguished set of free generators $S$; this set is part of the data. The complex does not depend on the particular prescribed values $\eta$. The coefficient module includes the given $\boldsymbol{F}_{S,\min}$-action. Here relative refers to the restriction on the marked generators, not to the relative cohomology of a pair of groups. The inclusion induces the relative-to-absolute comparison map
\[
 c_{\mathrm{rel}}^n:H_{\mathrm{rel}}^n(\boldsymbol{F}_{S,\min};\boldsymbol{A})\longrightarrow H_{\mathrm{crs}}^n(\boldsymbol{F}_{S,\min};\boldsymbol{A}).
\]
\end{definition}
This complex is covariant in equivariant coarse module homomorphisms and contravariant for homomorphisms of marked free groups which send each marked generator to a marked generator, with the coefficient action pulled back. These statements follow from Proposition~\ref{th:intrinsic} and commutation of restriction with the corresponding cochain maps. The quotient of the absolute complex by the relative complex is the two-term complex
\[
 C^0_{\mathrm{crs}}(\boldsymbol{F}_{S,\min};\boldsymbol{A})
 \xrightarrow{r\delta_0}\operatorname{Mor}_{\mathrm{Crs}}(\boldsymbol{S}_{\min},\boldsymbol{A})
\]
in degrees zero and one.

\begin{proposition}[{The marking exact sequence; cf.~\cite[Theorem~1.3.1]{Weibel}}]\label{prop:markingexact}
There is a natural short exact sequence
\begin{equation}\label{eq:markingexact}
\begin{aligned}
 0\longrightarrow
 \frac{\operatorname{Mor}_{\mathrm{Crs}}(\boldsymbol{S}_{\min},\boldsymbol{A})}
 {r(Z^1_{\mathrm{crs}}(\boldsymbol{F}_{S,\min};\boldsymbol{A}))}
 &\xrightarrow{\ \delta\ } H_{\mathrm{rel}}^2(\boldsymbol{F}_{S,\min};\boldsymbol{A})\\
 &\xrightarrow{\ c_{\mathrm{rel}}^2\ } H^2_{\mathrm{crs}}(\boldsymbol{F}_{S,\min};\boldsymbol{A})
 \longrightarrow0 .
\end{aligned}
\end{equation}
The first nonzero arrow is induced by the differential: it sends $[\eta]$ to $[\delta t]_{\mathrm{rel}}$ for any $t\in C^1_{\mathrm{crs}}(\boldsymbol{F}_{S,\min};\boldsymbol{A})$ satisfying $r(t)=\eta$. In degrees $n\ge3$ the comparison map is an isomorphism.
\end{proposition}
\begin{proof}
Apply the standard long exact sequence \cite[Theorem~1.3.1]{Weibel} to the inclusion of the relative complex and its two-term quotient. Suppressing the common arguments $(\boldsymbol{F}_{S,\min};\boldsymbol{A})$ of the complexes and cohomology groups, the relevant portion is
\[
 H^1_{\mathrm{crs}}\longrightarrow H^1(C^\bullet_{\mathrm{crs}}/C^\bullet_{\mathrm{rel}})
 \xrightarrow{\ \delta\ } H^2_{\mathrm{rel}}
 \xrightarrow{\ c_{\mathrm{rel}}^2\ }H^2_{\mathrm{crs}}
 \longrightarrow H^2(C^\bullet_{\mathrm{crs}}/C^\bullet_{\mathrm{rel}}).
\]
By the description of the quotient complex above,
\[
 H^1(C^\bullet_{\mathrm{crs}}/C^\bullet_{\mathrm{rel}})
 =\frac{\operatorname{Mor}_{\mathrm{Crs}}(\boldsymbol{S}_{\min},\boldsymbol{A})}{r(B^1_{\mathrm{crs}})},
 \qquad
 H^n(C^\bullet_{\mathrm{crs}}/C^\bullet_{\mathrm{rel}})=0\quad(n\ge2).
\]
The first arrow is induced by restriction $r$, and its image is $r(Z^1_{\mathrm{crs}})/r(B^1_{\mathrm{crs}})$. Exactness therefore gives \eqref{eq:markingexact}, with the first nonzero arrow induced by the connecting homomorphism $[\eta]\mapsto[\delta t]_{\mathrm{rel}}$, where $r(t)=\eta$. Naturality follows from that of the long exact sequence. The vanishing of the quotient cohomology in degrees at least two also gives the claimed isomorphisms in degrees $n\ge3$.
\end{proof}

The kernel in \eqref{eq:markingexact} measures precisely the failure of prescribed generator values to extend to $1$-cocycles; it can be nonzero even when an absolute obstruction vanishes. In particular, if restriction of $1$-cocycles to $S$ is surjective, then relative and absolute degree-two cohomology agree. If every coarse $1$-cocycle is zero, the kernel identifies with the entire group of prescribed generator maps. Proposition~\ref{prop:absoluteobstruction} illustrates the first case.

\subsection{Twisted products and the relative obstruction}\label{sec:relative}
We now apply the free-group realization criterion of Theorem~\ref{th:freelifting} to twisted products and formulate the corresponding obstruction in relative cohomology.

Let $\boldsymbol{G}$ be a coarse group, $\boldsymbol{A}$ a coarse $\boldsymbol{G}$-module, and $f\in Z^2_{\mathrm{crs}}(\boldsymbol{G};\boldsymbol{A})$ a normalized cocycle, meaning that $f(e,g)=f(g,e)=0$ as morphisms in $\Coarse$. On the product coarse space $\boldsymbol{G}\times\boldsymbol{A}$ consider the multiplication
\begin{equation}\label{lift:twisted}
 (g,a)\ast(h,b)=(g\ast h,\ a+g\cdot b+f(g,h)).
\end{equation}
The classical factor-set construction of a group extension (cf. \cite[\S6.6]{Weibel}) applies internally in $\Coarse$: associativity is the equation $\delta f=0$, normalization gives the unit $(e,0)$, and the inverse is represented by $(g,a)^{-1}=(g^{-1},-g^{-1}\cdot(a+f(g,g^{-1})))$. All these maps are controlled. This shows that the construction defines a group object without requiring the identities to hold pointwise for the chosen representatives. The resulting coarse group is denoted by $\boldsymbol{G}\times_f\boldsymbol{A}$.

Let $\boldsymbol{G}$ and $\boldsymbol{A}$ have underlying sets $G$ and $A$, respectively. Suppose that $\boldsymbol{p}:\boldsymbol{F}_{G\times A,\min}\to\boldsymbol{G}$ is a coarse homomorphism with representative $p$ satisfying $p(g,a)=g$ on the free generators. Regard $\boldsymbol{A}$ as a coarse $\boldsymbol{F}_{G\times A,\min}$-module via $\boldsymbol{p}$, denoting it by $\boldsymbol{A}_p$ and its differential by $\delta_p$. Choose a $1$-cochain $t\in C^1_{\mathrm{crs}}(\boldsymbol{F}_{G\times A,\min};\boldsymbol{A}_p)$ with $t(g,a)=a$ on the generators (for a representative). By naturality and $\delta_p^2=0$, $\boldsymbol{p}^*f+\delta_p t$ is a $2$-cocycle. The class
\begin{equation}\label{lift:relativeclass}
 [\boldsymbol{p}^*f+\delta_p t]_{\mathrm{rel}}\in H_{\mathrm{rel}}^2(\boldsymbol{F}_{G\times A,\min};\boldsymbol{A}_p)
\end{equation}
is independent of the choice of $t$: any two choices differ by an element of $\ker r$. Its image under $c_{\mathrm{rel}}^2$ is $\boldsymbol{p}^*[f]_{\mathrm{crs}}$. These classes fit into the commutative diagram
\[
\begin{tikzcd}[column sep=large,row sep=large]
 Z^2_{\mathrm{crs}}(\boldsymbol{G};\boldsymbol{A}) \arrow[r] \arrow[d] & H^2_{\mathrm{rel}}(\boldsymbol{F}_{G\times A,\min};\boldsymbol{A}_p) \arrow[d,"c_{\mathrm{rel}}^2"]\\
 H^2_{\mathrm{crs}}(\boldsymbol{G};\boldsymbol{A}) \arrow[r,"\boldsymbol{p}^*"'] & H^2_{\mathrm{crs}}(\boldsymbol{F}_{G\times A,\min};\boldsymbol{A}_p).
\end{tikzcd}
\]
Here the left vertical arrow is the canonical projection to cohomology, and the upper horizontal arrow is the affine map $f\mapsto[\boldsymbol{p}^*f+\delta_p t]_{\mathrm{rel}}$, for fixed $\boldsymbol{p}$ and $t$.

\begin{theorem}[Relative obstruction for a twisted product]\label{th:relativeextension}
The coarse group $\boldsymbol{G}\times_f\boldsymbol{A}$ is realizable if and only if there exists a coarse homomorphism $\boldsymbol{p}:\boldsymbol{F}_{G\times A,\min}\to\boldsymbol{G}$ with representative $p$ satisfying $p(g,a)=g$ on the free generators, for which the class \eqref{lift:relativeclass} vanishes.
\end{theorem}
\begin{proof}
The class vanishes precisely when there exists $b\in\ker r$ with $\delta_p b=\boldsymbol{p}^*f+\delta_p t$. Equivalently, the cochain $t-b$ satisfies
\begin{equation}\label{lift:vertical}
 r(t-b)=r(t),\qquad \delta_p(t-b)+\boldsymbol{p}^*f=0.
\end{equation}
Consider the morphism
\[
 (\boldsymbol{p},t-b):\boldsymbol{F}_{G\times A,\min}\longrightarrow\boldsymbol{G}\times_f\boldsymbol{A},
\]
represented by $x\mapsto(p(x),(t-b)(x))$. In the following computations, equalities are understood as identities of morphisms in $\Coarse$. Since $\boldsymbol{p}$ is a coarse homomorphism,
\[
 p(xy)=p(x)\ast p(y).
\]
For the second coordinate, the second condition in \eqref{lift:vertical} gives
\begin{align*}
 0&=(\delta_p(t-b)+\boldsymbol{p}^*f)(x,y)\\
  &=(t-b)(x)+p(x)\cdot(t-b)(y)\\
  &\quad -(t-b)(xy)+f(p(x),p(y)).
\end{align*}
Consequently,
\begin{align*}
 (t-b)(xy)&=(t-b)(x)+p(x)\cdot(t-b)(y)\\
 &\quad+f(p(x),p(y)).
\end{align*}
Hence
\[
 \bigl(p(xy),(t-b)(xy)\bigr)
 =\bigl(p(x),(t-b)(x)\bigr)\ast\bigl(p(y),(t-b)(y)\bigr).
\]
Thus $(\boldsymbol{p},t-b)$ is a coarse homomorphism.

Moreover, the first condition in \eqref{lift:vertical}, together with $p(g,a)=g$ and $t(g,a)=a$ on the free generators, gives
\[
 (p,t-b)|_{G\times A}\cl\id_{G\times A}.
\]
Its representative can therefore be corrected on the generators to take these values exactly. Theorem~\ref{th:freelifting} then gives realizability.

Conversely, suppose that $\boldsymbol{G}\times_f\boldsymbol{A}$ is realizable. By Theorem~\ref{th:freelifting}, there is a coarse homomorphism
\[
 (\boldsymbol{p},\boldsymbol{u}):\boldsymbol{F}_{G\times A,\min}\longrightarrow\boldsymbol{G}\times_f\boldsymbol{A}
\]
with representatives satisfying $p(g,a)=g$ and $u(g,a)=a$ on the free generators. Its first coordinate $\boldsymbol{p}$ is a coarse homomorphism. By \eqref{lift:twisted}, preservation of multiplication in the second coordinate gives
\[
 u(xy)=u(x)+p(x)\cdot u(y)+f(p(x),p(y))
\]
as an identity of morphisms in $\Coarse$. Hence
\begin{align*}
 0&=u(x)+p(x)\cdot u(y)-u(xy)+f(p(x),p(y))\\
  &= (\delta_p\boldsymbol{u}+\boldsymbol{p}^*f)(x,y).
\end{align*}
In particular, $\delta_p\boldsymbol{u}=-\boldsymbol{p}^*f$. Choose $t$ as in the definition of \eqref{lift:relativeclass} and put $b=t-\boldsymbol{u}$. Since $t$ and $\boldsymbol{u}$ have the same restriction to the free generators, $r(b)=0$. Moreover,
\[
 \delta_p b=\delta_p t-\delta_p\boldsymbol{u}
 =\delta_p t+\boldsymbol{p}^*f.
\]
Thus $\boldsymbol{p}^*f+\delta_p t\in\delta_p(\ker r)$, so the class \eqref{lift:relativeclass} vanishes, as required.
\end{proof}

Under a change of coordinates $(g,a)\mapsto(g,a-h(g))$ by a normalized coarse $1$-cochain $h$, the multiplier becomes $f+\delta h$. On the same free generators the new second coordinate is $a-h(g)$, so $t-\boldsymbol{p}^*h$ has the required values. The expression in \eqref{lift:relativeclass} is unchanged. Equivalently, one can reindex the free generators by the new coordinates.

\begin{corollary}[The class of an abelian coarse group]\label{cor:relativeabelian}
Let $\boldsymbol{A}$ be an abelian coarse group with underlying set $A$. For any $1$-cochain $t$ with representative satisfying $t(a)=a$ on the free generators, the class
\[
 [\delta t]_{\mathrm{rel}}\in H_{\mathrm{rel}}^2(\boldsymbol{F}_{A,\min};\boldsymbol{A})
\]
vanishes if and only if $\boldsymbol{A}$ is realizable. Here the action is trivial.
\end{corollary}
\begin{proof}
Apply Theorem~\ref{th:relativeextension} with trivial base and zero cocycle. In this case the required coarse homomorphism is a $1$-cocycle extending the prescribed generator values. Although $\delta t$ is an absolute coboundary, its relative vanishing requires a correction trivial on the generators.
\end{proof}

\begin{proposition}[Absolute obstruction for modules with exact operations]\label{prop:absoluteobstruction}
\begin{enumerate}[label=\textup{(\roman*)},leftmargin=*]
\item Let $A$ be an abelian $F_S$-module equipped with a coarse structure for which addition, inversion and the action of $\boldsymbol{F}_{S,\min}$ are controlled. Then the comparison map
\[
 c_{\mathrm{rel}}^2:H_{\mathrm{rel}}^2(\boldsymbol{F}_{S,\min};\boldsymbol{A})
 \longrightarrow H_{\mathrm{crs}}^2(\boldsymbol{F}_{S,\min};\boldsymbol{A})
\]
is an isomorphism.
\item Let $G$ be a set-group, let $A$ be an abelian $G$-module with controlled group operations and controlled $\boldsymbol{G}_{\min}$-action, and let $f\in Z^2_{\mathrm{crs}}(\boldsymbol{G}_{\min};\boldsymbol{A})$ be normalized. For every free presentation $\pi:F_S\twoheadrightarrow G$, with the coefficient action pulled back along $\pi$, one has
\[
 \boldsymbol{G}_{\min}\times_f\boldsymbol{A}\text{ is realizable}
 \quad\Longleftrightarrow\quad
 \boldsymbol\pi^*[f]_{\mathrm{crs}}=0.
\]
\item If, in addition, $G$ is free, then
\[
 \boldsymbol{G}_{\min}\times_f\boldsymbol{A}\text{ is realizable}
 \quad\Longleftrightarrow\quad [f]_{\mathrm{crs}}=0.
\]
\end{enumerate}
\end{proposition}
\begin{proof}
For \textup{(i)}, let $a:S\to A$ represent any prescribed marking. By freeness, the assignment $s\mapsto(a(s),s)$ extends to a set-group homomorphism $F_S\to A\rtimes F_S$. Its first coordinate is a crossed homomorphism $z:F_S\to A$ satisfying $z(s)=a(s)$ on the generators. Since $F_S$ has the minimal coarse structure, $z$ is controlled and represents a coarse $1$-cocycle. Thus restriction of coarse $1$-cocycles to the generators is surjective, and Proposition~\ref{prop:markingexact} gives the isomorphism.

For \textup{(ii)}, since the base has the minimal coarse structure, the only possible first coordinate in Theorem~\ref{th:relativeextension} is the set-group homomorphism $q:F_{G\times A}\twoheadrightarrow G$ sending $(g,a)$ to $g$ on the free generators. The action pulled back along $q$ is an exact controlled action. By \textup{(i)}, the relative class \eqref{lift:relativeclass} vanishes precisely when its absolute image $\boldsymbol{q}^*[f]_{\mathrm{crs}}$ vanishes. Theorem~\ref{th:relativeextension} gives the criterion for $q$.

For any free presentation $\pi:F_S\twoheadrightarrow G$, freeness and surjectivity give homomorphisms $a:F_S\to F_{G\times A}$ and $b:F_{G\times A}\to F_S$ satisfying $qa=\pi$ and $\pi b=q$. All the groups involved carry the minimal coarse structure. By functoriality of pullback, $\boldsymbol\pi^*[f]_{\mathrm{crs}}=0$ if and only if $\boldsymbol{q}^*[f]_{\mathrm{crs}}=0$. This proves \textup{(ii)}.

For \textup{(iii)}, take the identity of the free group $G$ as the free presentation in \textup{(ii)}. Equivalently, any epimorphism onto a free group has a homomorphic section, so its pullback on coarse bar cohomology is injective.
\end{proof}

\subsection{Application: a combinatorial family of nonrealizable coarse groups}\label{sec:combinatorial}
We construct twisted products over $\boldsymbol{Z}_{\min}$ with discrete abelian coefficients from the image of a connecting homomorphism. Proposition~\ref{prop:firstcohomology} describes all classes in the first coarse bar cohomology with integer coefficients. Computing their images gives explicit absolute obstructions to realizability by Proposition~\ref{prop:absoluteobstruction}; exactness reduces the computation to a lifting problem in degree one. The cohomological orders of the classes will distinguish infinitely many nonrealizable coarse groups; we also give a concrete description of the models inside $\Z\wr\Z$.

\subsubsection*{The coefficient sequence}
Consider the free abelian group
\[
 \bigoplus_{i\in\Z}\Z,
\]
whose elements are finitely supported integer sequences $P=(P_i)_{i\in\Z}$. Let $e_i$ be the canonical basis element with value one in coordinate $i$ and zero elsewhere, so that $P=\sum_i P_i e_i$. Equip the group with the metric coarse structure induced by the $\ell^1$-metric
\[
 d(P,Q)=\sum_{i\in\Z}|P_i-Q_i|.
\]
As above, $\boldsymbol{Z}$ denotes the additive coarse group with the metric $d(n,m)=|n-m|$.

The summation (augmentation) map is the additive homomorphism
\[
 \varepsilon:\bigoplus_{i\in\Z}\Z\longrightarrow\Z,\qquad
 P\longmapsto\sum_{i\in\Z}P_i.
\]
The augmentation ideal is its kernel:
\[
 I_{\Z}:=\ker\varepsilon=\left\{P\in\bigoplus_{i\in\Z}\Z:\sum_{i\in\Z}P_i=0\right\}.
\]
Give $I_{\Z}$ the induced coarse structure. Write $\bigoplus_{i\in\Z}\boldsymbol{Z}$ and $\boldsymbol{I}_{\Z}$ for the direct sum equipped with the above metric coarse structure and its kernel equipped with the induced structure, respectively. Addition and inversion are controlled in $\bigoplus_{i\in\Z}\boldsymbol{Z}$, $\boldsymbol{I}_{\Z}$ and $\boldsymbol{Z}$. We take $\boldsymbol{Z}_{\min}$ as the base coarse group, acting on the direct sum by permutations of the coordinates: each $n\in\Z$ sends the $i$-th coordinate to the $(i+n)$-th coordinate. Explicitly,
\[
 n\cdot e_i=e_{i+n}.
\]
The action preserves $I_{\Z}$ and we take the trivial action on $\boldsymbol{Z}$. The shifts are isometries for the $\ell^1$-metric, so these actions are controlled since $\boldsymbol{Z}_{\min}$ has the minimal coarse structure.

The augmentation gives an exact sequence of modules over a set-group
\[
 0\longrightarrow I_{\Z}\longrightarrow\bigoplus_{i\in\Z}\Z\xrightarrow{\varepsilon}\Z\longrightarrow0.
\]
The inclusion reflects entourages, and $\varepsilon$ is $1$-Lipschitz and has a controlled additive section $k\mapsto ke_0$. This section is not equivariant. By Corollary~\ref{cor:splitcoeff}, the sequence is admissible and the associated long exact sequence in coarse bar cohomology contains
\begin{equation}\label{eq:combinatorialexact}
\begin{tikzcd}[column sep=small]
H^1_{\mathrm{crs}}(\boldsymbol{Z}_{\min};\bigoplus_{i\in\Z}\boldsymbol{Z})\arrow[r,"\boldsymbol\varepsilon_*"]&
H^1_{\mathrm{crs}}(\boldsymbol{Z}_{\min};\boldsymbol{Z})\arrow[r,"\partial"]&
H^2_{\mathrm{crs}}(\boldsymbol{Z}_{\min};\boldsymbol{I}_{\Z}).
\end{tikzcd}
\end{equation}

\subsubsection*{The twisted product and its realization obstruction}
By Proposition~\ref{prop:firstcohomology}, an arbitrary class in $H^1_{\mathrm{crs}}(\boldsymbol{Z}_{\min};\boldsymbol{Z})$ is represented, for a unique $r\in\R$, by
\[
 q_r:\Z\longrightarrow\Z,\qquad q_r(n)=\lfloor rn\rfloor.
\]
We compute its image under the connecting homomorphism in \eqref{eq:combinatorialexact}. Compose $q_r$ with the additive section of $\varepsilon$ defined above to obtain the lift $t_r$ with values in the direct sum,
\[
 t_r(n)=q_r(n)e_0.
\]
Its differential is
\begin{align*}
 (\delta t_r)(n,m)&=n\cdot t_r(m)-t_r(n+m)+t_r(n)\\
 &=q_r(m)e_n-q_r(n+m)e_0+q_r(n)e_0\\
 &=q_r(m)(e_n-e_0)+(\delta q_r)(n,m)e_0.
\end{align*}
The second summand is bounded, since
\[
 (\delta q_r)(n,m)=q_r(m)-q_r(n+m)+q_r(n)\in\{-1,0\}.
\]
The first summand takes values in $I_{\Z}$, because $\varepsilon(e_n-e_0)=0$. Hence, by the construction of the connecting homomorphism in Proposition~\ref{prop:admissible}, the function
\begin{equation}\label{eq:combinatorialcocycle}
 f_r(n,m)=q_r(m)(e_n-e_0)
\end{equation}
represents a coarse $2$-cocycle with
\[
 [f_r]_{\mathrm{crs}}=\partial[\boldsymbol{q}_r].
\]
Indeed, $f_r$ is controlled since the domain has the minimal coarse structure, and its image under inclusion of the kernel represents the same coarse cochain as $\delta t_r$. It is normalized since $q_r(0)=0$ and $e_0-e_0=0$.

We now form the coarse group $\boldsymbol{X}_r=\boldsymbol{Z}_{\min}\times_{f_r}\boldsymbol{I}_{\Z}$, with multiplication
\begin{equation}\label{eq:combinatorialproduct}
 (n,P)\ast(m,Q)=(n+m,P+n\cdot Q+f_r(n,m)).
\end{equation}
Since $\Z$ is free and $I_{\Z}$ is a module with exact group operations and action, all of which are controlled, Proposition~\ref{prop:absoluteobstruction}\textup{(iii)} gives
\[
 \boldsymbol{X}_r\text{ is realizable}\quad\Longleftrightarrow\quad [f_r]_{\mathrm{crs}}=0.
\]

\subsubsection*{Computation of the obstruction}
By exactness of \eqref{eq:combinatorialexact},
\[
 [f_r]_{\mathrm{crs}}=\partial[\boldsymbol{q}_r]=0\quad\Longleftrightarrow\quad
 [\boldsymbol{q}_r]\in\im\boldsymbol\varepsilon_*.
\]
Thus it remains to compute the image of $\boldsymbol\varepsilon_*$ in $H^1_{\mathrm{crs}}(\boldsymbol{Z}_{\min};\boldsymbol{Z})\cong\R$. The following lemma provides the estimate needed to determine when a lift exists.

\begin{lemma}[Approximation by fixed points]\label{lem:cycliccoefficients}
Let $n\ge1$ and equip $\bigoplus_{i\in\Z/n\Z}\Z$ with the $\ell^1$-metric and the cyclic shift action $(m\cdot P)_i=P_{i-m}$, with indices read modulo $n$. Suppose that $P\in\bigoplus_{i\in\Z/n\Z}\Z$ satisfies
\[
 d(P,m\cdot P)\le N
\]
for every $m\in\Z$. Then there exists a fixed point $(c,\ldots,c)$ of this action, with $c\in\Z$, such that
\[
 d(P,(c,\ldots,c))\le N.
\]
\end{lemma}
\begin{proof}
By hypothesis, $d(P,m\cdot P)=\sum_i|P_i-P_{i-m}|\le N$ for every $m$. Counting over all cyclic shifts gives
\[
 \sum_{j=0}^{n-1}\sum_{i=0}^{n-1}|P_i-P_j|
 =\sum_{m=0}^{n-1}\sum_{i=0}^{n-1}|P_i-P_{i-m}|\le nN.
\]
Hence some $j$ satisfies $\sum_i|P_i-P_j|\le N$. Taking $c=P_j$ and $R_i=P_i-c$, we obtain $P=(c,\ldots,c)+R$ with $d(R,0)=\sum_i|P_i-c|\le N$.
\end{proof}

\begin{proposition}\label{prop:augmentationimage}
Under the identification $H^1_{\mathrm{crs}}(\boldsymbol{Z}_{\min};\boldsymbol{Z})\cong\R$ of Proposition~\ref{prop:firstcohomology}, the image of $\boldsymbol\varepsilon_*$ in \eqref{eq:combinatorialexact} is precisely $\Z$. Equivalently, the class $[\boldsymbol{q}_r]$ lies in this image if and only if $r\in\Z$.
\end{proposition}
\begin{proof}
Suppose that $[\boldsymbol{q}_r]$ lies in the image of $\boldsymbol\varepsilon_*$. Then there exists a class
\[
 [\boldsymbol{P}]\in H^1_{\mathrm{crs}}(\boldsymbol{Z}_{\min};\bigoplus_{i\in\Z}\boldsymbol{Z}),
 \qquad \boldsymbol\varepsilon_*[\boldsymbol{P}]=[\boldsymbol{q}_r],
\]
represented by a coarse $1$-cocycle $\boldsymbol{P}$. Choose a representative $P:\Z\to\bigoplus_{i\in\Z}\Z$ and write $P_n=P(n)$ for its value at $n$.
Since the $1$-coboundaries vanish for the trivial action on $\boldsymbol{Z}$, as in Proposition~\ref{prop:firstcohomology}, equality of the cohomology classes implies $\boldsymbol\varepsilon\circ\boldsymbol{P}=\boldsymbol{q}_r$ as coarse $1$-cochains. On representatives this says that
\[
 \varepsilon(P_n)\cl q_r(n).
\]
In particular, the integers $\varepsilon(P_n)-q_r(n)$ form a bounded set.

The fact that $\boldsymbol{P}$ is a coarse $1$-cocycle means that $\delta\boldsymbol{P}=0$. By the formula for the bar differential with the shift action, we have
\[
 (\delta P)(n,m)=n\cdot P_m-P_{n+m}+P_n.
\]
Since $\delta P$ is close to the zero map on $\Z^2$, we obtain
\[
 P_{n+m}\cl P_n+n\cdot P_m.
\]
That is, $d(P_{n+m},P_n+n\cdot P_m)$ is uniformly bounded over $n,m\in\Z$. Interchanging $n$ and $m$ and using $n+m=m+n$, we also have $P_{n+m}\cl P_m+m\cdot P_n$. Subtracting gives
\[
 P_n-m\cdot P_n\cl P_m-n\cdot P_m.
\]
Thus, for some fixed $N\in\N$ and all $n,m\in\Z$,
\[
 d(P_n-m\cdot P_n,P_m-n\cdot P_m)\le N.
\]
For each positive integer $n$, the reduction of indices modulo $n$ induces an additive homomorphism
\[
 \bigoplus_{i\in\Z}\Z\longrightarrow
 \bigoplus_{j\in\Z/n\Z}\Z,\qquad
 e_i\longmapsto e_{i\bmod n}.
\]
Here $e_{i\bmod n}$ is the corresponding canonical basis element of the target. This homomorphism is equivariant with respect to the shift actions and is $1$-Lipschitz for the $\ell^1$-metrics.

Let $\overline P_n$ denote the image of $P_n$ under this homomorphism. The shift by $n$ is the identity on the target, so the image of $P_m-n\cdot P_m$ is zero for every $m$. By the $1$-Lipschitz property and equivariance of the homomorphism, the preceding estimate gives
\[
 d(\overline P_n-m\cdot\overline P_n,0)\le N.
\]
Equivalently,
\[
 d(\overline P_n,m\cdot\overline P_n)\le N.
\]
By Lemma~\ref{lem:cycliccoefficients},
\[
 \overline P_n=(c_n,\ldots,c_n)+R_n,
\]
where $c_n\in\Z$ and $d(R_n,0)\le N$. The augmentation factors through this homomorphism; we also denote the sum of the coefficients on $\bigoplus_{i\in\Z/n\Z}\Z$ by $\varepsilon$. Therefore
\[
 \varepsilon(P_n)=nc_n+\varepsilon(R_n),\qquad \varepsilon(R_n)\in\{-N,\ldots,N\}.
\]
Since $\varepsilon(P_n)$ is close to $\lfloor rn\rfloor$, there is a constant $C$ such that $|\lfloor rn\rfloor-nc_n|\le C$ for every positive $n$. Hence
\[
 |r-c_n|\le (C+1)/n.
\]
As $n\to\infty$, the right-hand side tends to zero, so $c_n\to r$. Since every $c_n$ is an integer and $\Z$ is closed in $\R$, we conclude that $r\in\Z$.

Conversely, for integral $r$ define
\[
 P_n=\begin{cases}
 r\sum_{i=0}^{n-1}e_i,&n>0,\\
 0,&n=0,\\
 -r\sum_{i=n}^{-1}e_i,&n<0.
 \end{cases}
\]
By the definition of $P_n$, we have $P_{n+1}-P_n=re_n$ for every $n\in\Z$. For $m>0$, summing these differences gives
\begin{align*}
 P_{n+m}-P_n
 &=\sum_{i=n}^{n+m-1}(P_{i+1}-P_i)
 =r\sum_{i=n}^{n+m-1}e_i\\
 &=n\cdot\left(r\sum_{i=0}^{m-1}e_i\right)
 =n\cdot P_m.
\end{align*}
Similarly, for $m<0$,
\begin{align*}
 P_{n+m}-P_n
 &=-\sum_{i=n+m}^{n-1}(P_{i+1}-P_i)
 =-r\sum_{i=n+m}^{n-1}e_i\\
 &=n\cdot\left(-r\sum_{i=m}^{-1}e_i\right)
 =n\cdot P_m.
\end{align*}
The same identity holds for $m=0$ since $P_0=0$. Thus for all $n,m\in\Z$,
\[
 (\delta P)(n,m)=n\cdot P_m-P_{n+m}+P_n=0.
\]
Since the domain has the minimal coarse structure, $P$ is controlled and represents a coarse $1$-cocycle $\boldsymbol{P}$. Moreover, as $\varepsilon(e_i)=1$ for every $i$, its augmentation is
\[
 \varepsilon(P_n)=rn=\lfloor rn\rfloor=q_r(n),
\]
where the second equality uses $r\in\Z$. Hence $\boldsymbol\varepsilon\circ\boldsymbol{P}=\boldsymbol{q}_r$, and passing to cohomology gives
\[
 \boldsymbol\varepsilon_*[\boldsymbol{P}]=[\boldsymbol{q}_r].
\]
This is the required lift.
\end{proof}

\begin{corollary}\label{cor:torsionbar}
Under the identification of Proposition~\ref{prop:firstcohomology}, the connecting homomorphism in \eqref{eq:combinatorialexact} induces an injective homomorphism
\[
 \R/\Z\lhook\joinrel\longrightarrow
 H^2_{\mathrm{crs}}(\boldsymbol{Z}_{\min};\boldsymbol{I}_{\Z}),\qquad
 r+\Z\longmapsto\partial[\boldsymbol{q}_r],
\]
whose image is $\im\partial$.
\end{corollary}
\begin{proof}
By the preceding lifting criterion and Proposition~\ref{prop:augmentationimage}, the homomorphism $r\mapsto\partial[\boldsymbol{q}_r]$ has kernel precisely $\Z$. Factoring by this kernel gives the assertion.
\end{proof}

\Needspace{7\baselineskip}
\subsubsection*{Realizability and nonisomorphism}
\begin{theorem}\label{th:combinatorial}
For $r\in\R$, the coarse group $\boldsymbol{X}_r$ defined by \eqref{eq:combinatorialproduct} is realizable if and only if $r\in\Z$. Both the base and the coefficient group are realizable.
\end{theorem}
\begin{proof}
By the realization criterion established above, realizability is equivalent to $[f_r]_{\mathrm{crs}}=\partial[\boldsymbol{q}_r]=0$. Corollary~\ref{cor:torsionbar} gives the equivalence with $r\in\Z$. The base and the coefficient group have controlled set-group operations. For integral $r$, the vanishing of $[f_r]_{\mathrm{crs}}$ also identifies $\boldsymbol{X}_r$, by a change of the second coordinate as in Section~\ref{sec:relative}, with the ordinary semidirect product equipped with the product coarse structure.
\end{proof}

To distinguish the nonrealizable models, we use the orders of their absolute coarse bar classes. By Corollary~\ref{cor:torsionbar}, if $r=p/d$ is in lowest terms with $d>0$, then $[f_r]_{\mathrm{crs}}$ has order exactly $d$. We show that this order is an invariant of the coarse group, even without requiring an isomorphism to preserve the base or the coefficients in advance.

\begin{corollary}\label{cor:combinatorialdistinct}
Let $r=p/d$ and $s=p'/d'$ be rational numbers in lowest terms, with $d,d'>0$. If $\boldsymbol{X}_r\cong\boldsymbol{X}_s$ as coarse groups, then $d=d'$. In particular, the coarse groups $\boldsymbol{X}_{1/d}$, $d\geq2$, form an infinite family of pairwise nonisomorphic nonrealizable coarse groups.
\end{corollary}
\begin{proof}
The additive coarse group $\boldsymbol{I}_{\Z}$ is coarsely connected: every element of $I_{\Z}$ can be obtained from zero by finitely many transfers of one unit between coordinates, each of which has $\ell^1$-length two. Since the first coordinate of $\boldsymbol{X}_r$ has the minimal coarse structure, the coarse components are precisely the sets $\{n\}\times I_{\Z}$, and the group of components is $\Z$.

Let $\boldsymbol\varphi:\boldsymbol{X}_r\to\boldsymbol{X}_s$ be a coarse group isomorphism with representative $\varphi$. It induces an automorphism $\alpha:\Z\to\Z$ of the group of components. In particular, its restriction to the identity component and the values on $(n,0)$ have the form
\[
 \varphi(0,P)=(0,u(P)),\qquad \varphi(n,0)=(\alpha(n),h(n)).
\]
The map $u:I_{\Z}\to I_{\Z}$ represents an additive coarse group isomorphism $\boldsymbol{u}$, since the inverse of $\boldsymbol\varphi$ likewise restricts to the identity component. The map $h:\Z\to I_{\Z}$ represents a coarse $1$-cochain because the domain has the minimal coarse structure.

By normalization of $f_r$ and $f_s$, the identity $(0,P)\ast(n,0)=(n,P)$ and preservation of multiplication give
\[
 \varphi(n,P)\cl(\alpha(n),u(P)+h(n))
\]
uniformly on $\Z\times I_{\Z}$. Applying $\varphi$ to $(n,0)\ast(0,P)=(n,n\cdot P)$ and comparing the second coordinates therefore gives
\[
 u(n\cdot P)+h(n)\cl h(n)+\alpha(n)\cdot u(P).
\]
Subtracting $h(n)$ yields $u(n\cdot P)\cl \alpha(n)\cdot u(P)$, uniformly in $n,P$. Thus $\boldsymbol{u}$ is an isomorphism of coarse $\boldsymbol{Z}_{\min}$-modules when the target module is equipped with the action obtained by pulling back the shift action along $\alpha$.

Finally, applying $\varphi$ to $(n,0)\ast(m,0)=(n+m,f_r(n,m))$ gives the relation
\[
\begin{aligned}
 u(f_r(n,m))+h(n+m)\cl{}& h(n)+\alpha(n)\cdot h(m)\\
 &+f_s(\alpha(n),\alpha(m)),
\end{aligned}
\]
uniformly in $n,m$. The difference between $\boldsymbol{u}\circ f_r$ and $\alpha^*f_s$ is consequently the coboundary $\delta h$ for the transported action. Passing to cohomology, we obtain
\[
 \boldsymbol{u}_*[f_r]_{\mathrm{crs}}=\alpha^*[f_s]_{\mathrm{crs}}.
\]
Both $\boldsymbol{u}_*$ and $\alpha^*$ are isomorphisms onto the cohomology group with the transported coefficients, by the functoriality of the coarse bar complex. Hence $[f_r]_{\mathrm{crs}}$ and $[f_s]_{\mathrm{crs}}$ have the same order. Corollary~\ref{cor:torsionbar} identifies these orders with $d$ and $d'$, respectively. The final assertion follows from Theorem~\ref{th:combinatorial}.
\end{proof}

\subsubsection*{Description inside a wreath product}
The underlying coarse groups in Theorem~\ref{th:combinatorial} admit a concrete description inside a single coarsified set-group. Consider the restricted wreath product
\[
 H=\Z\wr\Z=\langle a,t\mid [t^iat^{-i},t^jat^{-j}]=1,\ i,j\in\Z\rangle.
\]
Writing $a_i=t^iat^{-i}$, its elements have unique normal forms $\bigl(\prod_i a_i^{k_i}\bigr)t^n$, with finitely supported integer exponents. Identifying this normal form with $(n,\sum_i k_i e_i)$, give $H$ the product of the minimal coarse structure on $\Z$ and the $\ell^1$-metric coarse structure on $\bigoplus_{i\in\Z}\Z$. In these coordinates the group law is
\[
 (n,P)(m,Q)=(n+m,P+n\cdot Q).
\]
Multiplication and inversion are controlled, since the shift action is controlled and the operations in the direct sum are controlled.

For each $r\in\R$, consider the subset with the induced coarse structure
\begin{equation}\label{eq:combinatorialsubset}
 \left\{\left(\prod_i a_i^{k_i}\right)t^n:\ \sum_i k_i=\lfloor rn\rfloor\right\}\subset H.
\end{equation}
For elements $h,k$ in this subset with respective $t$-exponents $n,m$, define
\begin{equation}\label{eq:combinatorialcorrection}
 h\ast k=a^{q_r(n+m)-q_r(n)-q_r(m)}hk.
\end{equation}
The exponent of the correcting letter is either zero or one. The correction is precisely what is needed to restore the condition in \eqref{eq:combinatorialsubset}.

The bijection from $\Z\times I_{\Z}$ to \eqref{eq:combinatorialsubset} given by
\[
 (n,P)\longmapsto (n,P+q_r(n)e_0)
\]
preserves and reflects entourages: related pairs must have equal $t$-exponents, and on each such component the bijection is an $\ell^1$-isometry. Under this bijection, the second coordinate of the corrected product \eqref{eq:combinatorialcorrection}, expressed back in $I_{\Z}$, is
\begin{align*}
 &P+n\cdot Q+q_r(n)e_0+q_r(m)e_n\\
 &\qquad+\bigl(q_r(n+m)-q_r(n)-q_r(m)\bigr)e_0-q_r(n+m)e_0\\
 &\quad=P+n\cdot Q+q_r(m)(e_n-e_0).
\end{align*}
This is exactly the second coordinate of \eqref{eq:combinatorialproduct}, so the bijection defines an isomorphism of coarse groups.

\begin{example}\label{ex:halfcombinatorial}
For $r=1/2$, the subset consists of those normal forms for which $\sum_i k_i=\lfloor n/2\rfloor$. The product is the ordinary product in $H$, except that one multiplies on the left by $a$ when both $t$-exponents are odd. For instance,
\[
 t\ast t=at^2,\qquad (t\ast t)\ast t=at^3,\qquad
 t\ast(t\ast t)=a_1t^3.
\]
The latter two elements are distinct but are at $\ell^1$-distance two, illustrating associativity in $\Coarse$. By Theorem~\ref{th:combinatorial}, this coarse group is nonrealizable.
\end{example}

\section{Normed coefficients and bounded cohomology}\label{sec:complex}
\subsection{Normed coefficients and representative-level defects}\label{sec:intrinsicbanach}
Let $\G$ be an arbitrary coarse group and let $V$ be a real normed space. Equip $V$ with the metric coarse structure induced by its norm and use its ordinary addition. Suppose that the resulting coarse group $\boldsymbol{V}$ is a coarse $\G$-module in the sense of Definition~\ref{def:coarsemodule}. No exact linear action or factorization through the component group is assumed here.

Denote by $C^n_{\mathrm{ctrl}}(\G,V)$ the vector space of controlled functions from the underlying coarse space $\G^n$ to $V$, and by $C_b^n(\G,V)$ its subspace of norm-bounded functions. All bounded functions are controlled.

\begin{proposition}[Isomorphism for normed coefficients]\label{prop:intrinsicquotient}
There is a natural isomorphism of abelian groups
\begin{equation}\label{crs:quotient}
C^n_{\mathrm{crs}}(\G;\boldsymbol{V})
\cong C^n_{\mathrm{ctrl}}(\G,V)/C_b^n(\G,V).
\end{equation}
The representative bar formula, using chosen controlled representatives of the coarse multiplication and action, induces the intrinsic differential on this quotient.
\end{proposition}
\begin{proof}
By the definition of $\Coarse$, two controlled functions into $V$ represent the same morphism precisely when their difference is bounded. The bar formula preserves control because it is a sum of composites of controlled maps. If $f$ is bounded, its action term is uniformly bounded: the representative of the action satisfies $g\cdot 0\cl 0$ uniformly in $g$, and control of the action bounds the difference between $g\cdot f$ and $g\cdot 0$. All other terms are bounded as well. The formula induces the intrinsic differential by its definition in Section~\ref{sec:intrinsic}. In particular, it is additive on the quotient, even if the chosen action representative is not exactly additive.
\end{proof}

\begin{remark}\label{rem:curvedbar}
For a general coarse group, the right-hand side of \eqref{crs:quotient} becomes a complex \emph{after taking the quotient}. Its numerator and denominator, with the representative bar operator, need not be cochain complexes: the operator need not be additive on representatives, and its square need not vanish. For example, using the exact trivial action and a controlled map $q:\G\to V$,
\begin{equation}\label{crs:square}
(\delta_{\ast}^2q)(g,h,k)
=q\bigl((g\ast h)\ast k\bigr)-q\bigl(g\ast(h\ast k)\bigr).
\end{equation}
Coarse associativity and control of $q$ make this expression bounded, but do not make it zero. In general, the coarse group and action identities ensure that the induced differential squares to zero in the quotient by Proposition~\ref{th:intrinsic}, so the square of the representative bar operator takes values in bounded functions.

Theorem~\ref{th:relativeextension} uses the intrinsic differential in $\Coarse$. To apply the ordinary bounded-cohomology comparison sequence to representatives in the normed-module setting below, we first pull the cocycle back to the free set-group in Theorem~\ref{th:freelifting} and use its exact group law and the induced exact isometric action. The resulting representative differential has square zero.
\end{remark}

\subsection{Quasi-cocycles and bounded cohomology}\label{sec:quasicocycles}
Let $G$ be a set-group (regarded as discrete) and $V$ a real normed $G$-module with an isometric action. Unless otherwise specified, $G$ is equipped with the minimal coarse structure. Denote by $C^n(G,V)$ the inhomogeneous cochains $G^n\to V$, and by $C_b^n(G,V)$ the subspace of bounded cochains. We use the ordinary inhomogeneous bar differential of \cite[\S1.7]{Frigerio}, with the exact group multiplication.
In particular, $(\delta q)(g,h)=gq(h)-q(gh)+q(g)$ and
\[(\delta f)(g,h,k)=gf(h,k)-f(gh,k)+f(g,hk)-f(g,h).\]
We have $\delta^2=0$ and $\|\delta f\|_\infty\le(n+2)\|f\|_\infty$ for bounded $n$-cochains. Write $H^n$ and $H_b^n$ for ordinary and bounded cohomology, respectively; see \cite[\S\S1.1, 1.4 and 1.6--1.7]{Frigerio}. All bounded cohomology in this paper is unreduced: a class of zero seminorm need not vanish. The exact part $EH_b^n$ is the kernel of the comparison map $\comp^n:H_b^n\to H^n$.

\begin{definition}[{Quasi-cocycles; cf.~\cite{FPS}}]
A quasi-cocycle of degree $n\ge1$ is a cochain $f\in C^n(G,V)$ with $\delta f\in C_b^{n+1}(G,V)$. Denote the space of these cochains by $QZ^n(G,V)$.
\end{definition}
Equip $G$ with the minimal coarse structure and $V$ with the metric coarse structure induced by its norm, denoting the latter coarse module by $\boldsymbol{V}$. Every function $G^n\to V$ is then controlled, and two such functions represent the same morphism in $\Coarse$ precisely when their difference is bounded. By Proposition~\ref{prop:intrinsicquotient}, using the exact group law and the exact isometric action, this identification respects the bar differential. Hence there is an isomorphism of cochain complexes
\[
 C^\bullet_{\mathrm{crs}}(\boldsymbol{G}_{\min};\boldsymbol{V})
 \cong C^\bullet(G,V)/C_b^\bullet(G,V).
\]
Thus for $n\ge1$,
\[
 H^n_{\mathrm{crs}}(\boldsymbol{G}_{\min};\boldsymbol{V})
 \cong H^n\bigl(C^\bullet(G,V)/C_b^\bullet(G,V)\bigr)
 \cong \frac{QZ^n(G,V)}{C_b^n(G,V)+\delta C^{n-1}(G,V)}.
\]
These are classes of quasi-cocycles modulo bounded cochains and ordinary coboundaries, not merely their bounded defects.
\begin{proposition}[{Standard comparison sequence; cf.~\cite[Theorem~1.3.1]{Weibel}}]\label{th:complex}
For $n\ge1$ there is a natural short exact sequence
\begin{equation}\label{exact}
0\longrightarrow H^n(G,V)/\im\comp^n\xrightarrow{\ \iota_n\ }H^n_{\mathrm{crs}}(\boldsymbol{G}_{\min};\boldsymbol{V})
\xrightarrow{\Theta_n} EH_b^{n+1}(G,V)\longrightarrow0,
\end{equation}
where $\iota_n$ sends the class of an ordinary cocycle to its class in the quotient complex, and $\Theta_n([f])=[\delta f]_b$. In particular, $f$ differs by a bounded cochain from an ordinary $n$-cocycle if and only if $[\delta f]_b=0$.
\end{proposition}
\begin{proof}
This is the relevant segment of the standard long exact sequence \cite[Theorem~1.3.1]{Weibel} for $0\to C_b^\bullet\to C^\bullet\to C^\bullet/C_b^\bullet\to0$, using the coarse bar identification above. The connecting map is $[f]\mapsto[\delta f]_b$. Its vanishing means precisely that $\delta f=\delta b$ for a bounded $n$-cochain $b$, so $f-b$ is a cocycle.
\end{proof}
\begin{remark}
For $n=1$, $\delta C^0\subseteq C_b^1$ since $\|gv-v\|\le2\|v\|$. For $n=2$, the term $\delta C^1$ must in general be retained in the denominator.
\end{remark}

\subsection{The relative class with normed coefficients}\label{sec:relativecomparison}
Let $V$ be a real normed $\pc(\G)$-module, meaning that the norm is invariant under the action of the component group. Equip $V$ with the metric coarse structure induced by its norm and write $\boldsymbol{V}$ for its image in $\Coarse$. Pull the action back along the component projection. The two entries of a pair in any entourage of $\G$ act by the same norm-preserving linear map, which preserves the distance between the two entries of a pair in $V$. Thus the pullback action is jointly controlled and makes $\boldsymbol{V}$ a coarse $\G$-module.

Write $G$ for the underlying set of $\boldsymbol{G}$. In Theorem~\ref{th:relativeextension} take $\boldsymbol{A}=\boldsymbol{V}$ and fix a coarse homomorphism $\boldsymbol{p}$ with $p(g,v)=g$ on the free generators. Composing $\boldsymbol{p}$ with the component projection gives a set-group homomorphism $F_{G\times V}\to\pc(\boldsymbol{G})$. Write $V_p$ for the normed $F_{G\times V}$-module obtained by restriction along this homomorphism.

\begin{proposition}[Isomorphisms for the relative class]\label{prop:relativecomparison}
There are isomorphisms of abelian groups
\begin{equation}\label{lift:comparison}
 H_{\mathrm{rel}}^2(\boldsymbol{F}_{G\times V,\min};\boldsymbol{V}_p)\cong
 H^2_{\mathrm{crs}}(\boldsymbol{F}_{G\times V,\min};\boldsymbol{V}_p)
 \cong H_b^3(F_{G\times V},V_p).
\end{equation}
The first isomorphism sends $[\alpha]_{\mathrm{rel}}$ to the absolute class $[\alpha]_{\mathrm{crs}}$ of the same cocycle. In particular, it sends $[\boldsymbol{p}^*f+\delta_p t]_{\mathrm{rel}}$ to $\boldsymbol{p}^*[f]_{\mathrm{crs}}$. The second is the connecting isomorphism $\Theta_2$ from Proposition~\ref{th:complex}. If $\widetilde f$ and $p$ are controlled representatives of $f$ and $\boldsymbol{p}$, it sends this class to $[\delta_{F_{G\times V}} f_p]_b$, where $f_p(u,v)=\widetilde f(p(u),p(v))$ and $\delta_{F_{G\times V}}$ uses the exact multiplication in $F_{G\times V}$.
\end{proposition}
\begin{proof}
The first isomorphism is Proposition~\ref{prop:absoluteobstruction}\textup{(i)} applied to the module $V_p$ with its exact action. Its value on the obstruction is $\boldsymbol{p}^*[f]_{\mathrm{crs}}$ because $\delta_p t$ is an absolute coboundary.

For the second isomorphism, apply the long exact sequence of Proposition~\ref{th:complex} to $F_{G\times V}$ and $V_p$. The relevant part is
\[
\underbrace{H^2(F_{G\times V},V_p)}_{=0}\longrightarrow
H^2_{\mathrm{crs}}(\boldsymbol{F}_{G\times V,\min};\boldsymbol{V}_p)\xrightarrow{\ \Theta_2\ }H_b^3(F_{G\times V},V_p)
\longrightarrow\underbrace{H^3(F_{G\times V},V_p)}_{=0}.
\]
The outer groups vanish because $F_{G\times V}$ is free (\cite[Corollary~1.6.23]{Loh}); hence $\Theta_2$ is an isomorphism. The degree shift comes from the connecting homomorphism: a degree-two cochain whose differential is bounded defines a degree-three bounded class via $[c]\mapsto[\delta_{F_{G\times V}}c]_b$. In particular, $f_p$ represents the pulled-back coarse cocycle and has bounded differential, giving $[\delta_{F_{G\times V}} f_p]_b$ as asserted.
\end{proof}
In particular, for a coarse base $\boldsymbol{G}$ and normed coefficients, $\boldsymbol{G}\times_f \boldsymbol{V}$ is realizable if and only if at least one coarse homomorphism $\boldsymbol{p}$ with the prescribed first coordinate on generators satisfies $[\delta_{F_{G\times V}} f_p]_b=0$. When the base is a set-group with its minimal structure, the first coordinate is uniquely determined on $F_{G\times V}$ by Proposition~\ref{prop:absoluteobstruction}\textup{(ii)}.

\subsection{Relation to group cohomology and metric coarse cohomology}\label{sec:coarsecohomcomparison}
Let $G$ be a set-group and $M$ a $G$-module. Write $\boldsymbol{G}_{\min}$ and $\boldsymbol{M}_{\min}$ for the corresponding objects in $\Coarse$ with the minimal coarse structures. Every map $G^n\to M$ is controlled, and two such maps are close exactly when they agree. The bar differential is then the ordinary group cohomology differential, so
\[
C^\bullet_{\mathrm{crs}}(\boldsymbol{G}_{\min};\boldsymbol{M}_{\min})\cong C^\bullet(G,M),
\qquad
H^n_{\mathrm{crs}}(\boldsymbol{G}_{\min};\boldsymbol{M}_{\min})\cong H^n(G,M).
\]
Keeping the minimal structure on $G$ and equipping the normed coefficient module with its metric coarse structure gives the quotient complex of Section~\ref{sec:quasicocycles}.

Roe's coarse cohomology $HX^n(X;R)$ is defined for metric spaces. In the tuple model, for every $r$ the tuples of diameter at most $r$ in the support of a cochain on $X^{n+1}$ lie in a bounded part of $X$. The differential is an alternating sum of coordinate deletions \cite[\S2.2]{Roe}. Margolis uses projective resolutions over metric spaces and maps of finite displacement. For constant coefficients $R$ his theory agrees with Roe's \cite[Definition~7.1 and Proposition~7.5]{Margolis}.

The theories agree in a particular specialization. Let $G$ be a countable group and $d$ a proper left-invariant metric. For a commutative coefficient ring $R$, Margolis identifies the coarse cohomology of the metric space $(G,d)$ with $H^n(G,RG)$, where $RG$ has the left regular action \cite[Corollary~8.9]{Margolis}. Combining this with the minimal-structure computation gives
\[
HX^n((G,d);R)\cong H^n_{\mathrm{crs}}(\boldsymbol{G}_{\min};(RG)_{\min}).
\]
On the right, the group and the group-ring module both have the minimal coarse structure.

For comparison, give $\Z^2$ its word metric and take the trivial coarse module $\boldsymbol{R}$. The projection $(m,n)\mapsto m$ is a controlled $1$-cocycle in our complex. It gives a nonzero class because the projection is unbounded and $1$-coboundaries for the trivial action vanish. Roe's $HX^1(\Z^2;\R)$ vanishes, since $\Z^2$ is coarsely equivalent to $\R^2$, whose compactly supported cohomology is concentrated in degree~$2$ \cite[Proposition~3.33 and Example~3.40]{Roe}. The same vanishing holds for Margolis's theory with constant real coefficients \cite[Proposition~7.5]{Margolis}.

\section{Coarse extensions and the degree-three obstruction}\label{sec:groups}
\subsection{Construction with normed coefficients}
We now specialize the twisted-product construction of Section~\ref{sec:relative} to a set-group $G$ with its minimal coarse structure and a real normed $G$-module $V$ with an isometric action. By Section~\ref{sec:quasicocycles}, every normalized quasi-$2$-cocycle $f\in QZ^2(G,V)$, i.e., $f(e,g)=f(g,e)=0$ for all $g\in G$, represents a coarse $2$-cocycle and hence defines the coarse group $\boldsymbol{G}_{\min}\times_f\boldsymbol{V}$ with multiplication \eqref{lift:twisted}. Its product coarse structure is induced by the vertical extended metric
\[
 d((g,u),(h,v))=\begin{cases}\|u-v\|,&g=h,\\+\infty,&g\ne h.\end{cases}
\]
No completeness assumption is needed here or in the free-presentation criterion below.

The term extension is justified categorically. The inclusion $i(v)=(e,v)$ and projection $p(g,v)=g$ represent coarse homomorphisms $\boldsymbol{i}$ and $\boldsymbol{p}$ giving a sequence
\[
 1\longrightarrow \boldsymbol{V}\xrightarrow{\boldsymbol{i}}\boldsymbol{G}_{\min}\times_f\boldsymbol{V}\xrightarrow{\boldsymbol{p}}\boldsymbol{G}_{\min}\longrightarrow1.
\]
Here $\boldsymbol{i}$ is the kernel of $\boldsymbol{p}$ and $\boldsymbol{p}$ is the cokernel of $\boldsymbol{i}$ in the category of coarse groups. Indeed, any coarse homomorphism annihilated by $\boldsymbol{p}$ has representatives with image in $\{e\}\times V$, since the target of $\boldsymbol{p}$ has the minimal coarse structure. It factors uniquely through $\boldsymbol{i}$, which is a coarse embedding. Conversely, if a coarse homomorphism $\boldsymbol{q}$ out of $\boldsymbol{G}_{\min}\times_f\boldsymbol{V}$ satisfies $\boldsymbol{q}\boldsymbol{i}=0$, use the section $s(g)=(g,0)$. The identity $(g,v)=(e,v)\ast(g,0)$ gives $\boldsymbol{q}=(\boldsymbol{q}\boldsymbol{s})\boldsymbol{p}$. Since $\boldsymbol{p}$ is a coarse homomorphism with a coarse section $\boldsymbol{s}$, precomposition with $\boldsymbol{p}\times\boldsymbol{p}$ detects equality of multiplication morphisms; hence $\boldsymbol{q}\boldsymbol{s}$ is a coarse homomorphism. Uniqueness follows from $\boldsymbol{p}\boldsymbol{s}=\id$. Thus the sequence is exact in the kernel--cokernel sense. The section $\boldsymbol{s}$ is a morphism of coarse spaces, not necessarily a coarse homomorphism (it is one precisely when $f$ is bounded). We study these explicitly coordinatized extensions, rather than arbitrary kernel--cokernel sequences of coarse groups.

For the trivial action on $V=\R$, an integer-valued $f$ defines an integer model $\boldsymbol{G}_{\min}\times_f\boldsymbol{Z}$ by the same multiplication formula, using the absolute-value metric in each vertical fiber. The inclusion
\[
 \boldsymbol{G}_{\min}\times_f\boldsymbol{Z}\hookrightarrow \boldsymbol{G}_{\min}\times_f\boldsymbol{R}
\]
is an exact coarse homomorphism and a coarse equivalence: every real coordinate lies within $1/2$ of an integer, uniformly over $G$. It is therefore an isomorphism of coarse groups. More generally, for a normalized real-valued $f$ let $f_{\Z}$ be its pointwise nearest-integer rounding (with $0$ rounded to $0$). Then
\[
 \|f-f_{\Z}\|_\infty\le\tfrac12,
 \qquad \|\delta f-\delta f_{\Z}\|_\infty\le2.
\]
Thus $f_{\Z}$ is again a normalized quasi-$2$-cocycle; the identity on $G\times\R$ preserves multiplication up to uniformly bounded error, and hence
\[
 \boldsymbol{G}_{\min}\times_f\boldsymbol{R}\cong \boldsymbol{G}_{\min}\times_{f_{\Z}}\boldsymbol{R}
 \cong \boldsymbol{G}_{\min}\times_{f_{\Z}}\boldsymbol{Z}
 \qquad\text{in }\Coarse.
\]

\begin{proposition}[Components and degree-three class]\label{prop:group}
The component group of $\boldsymbol{G}_{\min}\times_f\boldsymbol{V}$ is $G$, and its identity component is the additive set-group $V$. Moreover, $[\delta f]_b$ lies in $EH_b^3(G,V)$.
\end{proposition}
\begin{proof}
The description of components follows directly from the vertical extended metric; normalization makes the multiplication on the identity component ordinary addition. The assertion about $[\delta f]_b$ follows from its definition and the comparison map.
\end{proof}
\begin{unnumberedremark}
Every class in $EH_b^3(G,V)$ is represented by $\delta f$ for a quasi-$2$-cocycle $f$, by definition of the comparison map. If $\|\delta f\|_\infty\le D$, evaluating at $(e,e,g)$ and $(g,e,e)$ shows that $\|f(e,g)-f(e,e)\|\le D$ and $\|f(g,e)-g f(e,e)\|\le D$. Thus setting $f(e,g)=f(g,e)=0$ is a bounded change, and gives a normalized representative of the same bounded class. For trivial real coefficients one can also round it to an integer-valued cochain.
\end{unnumberedremark}

\subsection{The relative class over a free presentation}
For any homomorphism $\pi:F_S\to G$, we regard $V$ as an $F_S$-module via $w\cdot v=\pi(w)v$; the underlying normed space is unchanged.
\begin{theorem}[Realizability via bounded cohomology]\label{th:pull}
Let $G$ be a group, $V$ a real normed $G$-module with isometric action, $f\in QZ^2(G,V)$ a normalized quasi-$2$-cocycle, and $\pi:F_S\twoheadrightarrow G$ any free presentation (with $S$ of arbitrary cardinality). Then
\begin{equation}\label{pull}
 \boldsymbol{G}_{\min}\times_f\boldsymbol{V}\text{ is realizable}\quad\Longleftrightarrow\quad
 \pi^*[\delta f]_b=0\text{ in }H_b^3(F_S,V).
\end{equation}
\end{theorem}
\begin{proof}
By Proposition~\ref{prop:absoluteobstruction}\textup{(ii)}, realizability is equivalent to $\boldsymbol\pi^*[f]_{\mathrm{crs}}=0$. Apply the comparison sequence of Proposition~\ref{th:complex} to $F_S$ with coefficients in $V$ pulled back along $\pi$. Since $H^2(F_S,V)=H^3(F_S,V)=0$ by freeness (\cite[Corollary~1.6.23]{Loh}), the connecting homomorphism $\Theta_2$ is an isomorphism from $H^2_{\mathrm{crs}}(\boldsymbol{F}_{S,\min};\boldsymbol{V})$ to $H_b^3(F_S,V)$. By naturality it sends $\boldsymbol\pi^*[f]_{\mathrm{crs}}$ to $\pi^*[\delta f]_b$. This proves \eqref{pull}.
\end{proof}
\begin{unnumberedremark}
The vanishing condition also yields an explicit realizing group. If $\pi^*[\delta f]_b=0$, choose a bounded $2$-cochain $d$ on $F_S$ such that $\pi^*f-d$ is an ordinary $2$-cocycle. Since $H^2(F_S,V)=0$ (\cite[Corollary~1.6.23]{Loh}), write $\pi^*f-d=\delta u$. On the semidirect product $H=V\rtimes F_S$, with pairs ordered as $(w,v)$ and multiplication $(w,v)(z,s)=(wz,v+\pi(w)s)$, define
\[
 T(w,v)=(\pi(w),v-u(w)).
\]
This map is surjective, and the difference between the second coordinates of $T((w,v)(z,s))$ and $T(w,v)\ast T(z,s)$ is $\delta u(w,z)-\pi^*f(w,z)=-d(w,z)$, which is uniformly bounded. Lemma~\ref{lem:inducedstructure} therefore equips $H$ with a coarse structure for which $T$ realizes $\boldsymbol{G}_{\min}\times_f\boldsymbol{V}$.
\end{unnumberedremark}
\begin{unnumberedremark}
If $[\delta f]_b=0$, Proposition~\ref{th:complex} shows that $f$ differs by a bounded cochain from an ordinary $2$-cocycle $a$ on $G$. This cocycle can be normalized without losing bounded closeness to $f$: for an ordinary cocycle, $a(e,g)=a(e,e)$ and $a(g,e)=g\cdot a(e,e)$, so subtracting the coboundary of the constant $1$-cochain with value $a(e,e)$ makes it normalized and changes it by a bounded cochain. The resulting exact group multiplication on $G\times V$ is uniformly close to the original coarse multiplication. Thus, under the stronger condition $[\delta f]_b=0$, the realization can be taken on the original set, preserving the base and module.
\end{unnumberedremark}
\begin{corollary}\label{cor:injectivepullback}
If $\pi^*$ is injective on $EH_b^3(G,V)$, then realizability is equivalent to $[\delta f]_b=0$. This holds for a free base with arbitrary coefficients. For amenable $G$ and trivial real coefficients, every such extension is realizable.
\end{corollary}
\begin{proof}
Theorem~\ref{th:pull} gives the first assertion. For a free base, the splitting used in Proposition~\ref{prop:absoluteobstruction}\textup{(iii)} gives injectivity also on bounded cohomology. For amenable $G$ the positive-degree bounded cohomology with trivial real coefficients vanishes (\cite[Corollary~3.7]{Frigerio}).
\end{proof}
\begin{remark}
The criterion is independent of the free presentation. Equivalently, realizability holds precisely when there is some group epimorphism $p:H\twoheadrightarrow G$ killing $[\delta f]_b$. For a finitely generated $G$ and the integer central model, the realizing set-group may be chosen as $F_d\times\Z$, with a suitable coarse structure, not necessarily its word-metric coarse structure. For trivial real coefficients, the mapping theorem gives an isometric isomorphism under epimorphisms with amenable kernel (\cite[Corollary~4.25]{Frigerio}).
\end{remark}

\subsection{Pullback of coarse extensions}\label{sec:pullbackfunctoriality}
The free-presentation criterion gives a stronger statement for twisted products over set-groups than the general result about coarse quotients: realizability is preserved even under base pullbacks along homomorphisms that are not surjective.

\begin{proposition}\label{prop:extensionpullback}
Let $u:H\to G$ be a group homomorphism, let $V$ be a real normed $G$-module with isometric action, and let $f\in QZ^2(G,V)$ be normalized. Regard $V$ as an $H$-module via $u$ and equip both base groups with their minimal coarse structures.
\begin{enumerate}[label=\textup{(\roman*)},leftmargin=*]
\item If $\boldsymbol{G}_{\min}\times_f\boldsymbol{V}$ is realizable, then $\boldsymbol{H}_{\min}\times_{u^*f}\boldsymbol{V}$ is realizable.
\item If $u$ is surjective, then $\boldsymbol{G}_{\min}\times_f\boldsymbol{V}$ is realizable if and only if $\boldsymbol{H}_{\min}\times_{u^*f}\boldsymbol{V}$ is realizable.
\end{enumerate}
The same conclusions hold for integer central models.
\end{proposition}
\begin{proof}
Choose free presentations $\pi_H:F_{S_H}\twoheadrightarrow H$ and $\pi_G:F_{S_G}\twoheadrightarrow G$. By freeness, there is a homomorphism $\widetilde u:F_{S_H}\to F_{S_G}$ satisfying $\pi_G\widetilde u=u\pi_H$. Naturality of the differential and pullback gives
\[
 \pi_H^*[\delta(u^*f)]_b=\widetilde u^*\pi_G^*[\delta f]_b.
\]
If $\boldsymbol{G}_{\min}\times_f\boldsymbol{V}$ is realizable, the right-hand side vanishes by Theorem~\ref{th:pull}. Applying the same theorem to $\pi_H$ proves \textup{(i)}.

If $u$ is surjective, $u\pi_H:F_{S_H}\twoheadrightarrow G$ is itself a free presentation. By Theorem~\ref{th:pull}, vanishing of $(u\pi_H)^*[\delta f]_b$ is equivalent to realizability of $\boldsymbol{G}_{\min}\times_f\boldsymbol{V}$, whereas vanishing of $\pi_H^*[\delta(u^*f)]_b$ is equivalent to realizability of $\boldsymbol{H}_{\min}\times_{u^*f}\boldsymbol{V}$. These classes coincide, proving \textup{(ii)}. For integer central models use the coarse group isomorphism with their real counterparts from Section~\ref{sec:groups}.
\end{proof}

This does not assert injectivity of pullback on bounded cohomology: the criterion tests vanishing only after passing to a free presentation.

\subsection{Classification and examples of nonrealizability via bounded cohomology}\label{sec:class}
The ordinary classification by factor sets uses $H^2(G,V)$ (cf. \cite[\S6.6]{Weibel}). Here the quotient by bounded errors and the possible change of the base and module must both be taken into account. For the following classification we additionally require the coefficient modules to be Banach spaces.
\begin{theorem}[Classification of extensions with Banach coefficients]\label{th:class}
Let $G,G'$ be groups and $V,V'$ isometric Banach modules over them, respectively. Then $\boldsymbol{G}_{\min}\times_f\boldsymbol{V}\cong \boldsymbol{G}'_{\min}\times_{f'}\boldsymbol{V}'$ as coarse groups if and only if there exist a group isomorphism $\alpha:G\to G'$ and a bounded linear isomorphism $L:V\to V'$ with bounded inverse such that, regarding $V'$ as a $G$-module via $g\cdot v'=\alpha(g)v'$, one has
\begin{equation}\label{class}
L(gv)=\alpha(g)L(v),\qquad L_*[f]=\alpha^*[f']\quad\text{in }H^2_{\mathrm{crs}}(\boldsymbol{G}_{\min};\boldsymbol{V}').
\end{equation}
For the integer central models, this amounts to $\lambda[f]=\alpha^*[f']$ for some $\lambda\in\R^\times$.
\end{theorem}
\begin{proof}
A coarse group isomorphism $T$ induces $\alpha$ on components. On the identity component write $T(e,v)=(e,q(v))$. As a coarse homomorphism of Banach additive groups, $q$ is uniformly close to a bounded linear map $L:V\to V'$ by \cite[Proposition~12.2.1, arXiv v3]{LV}. Applying the same proposition to a coarse inverse gives a bounded linear map $L':V'\to V$. Since $L'L$ and $LL'$ are close to the corresponding identities and linear maps that are uniformly close are equal (by scaling), $L$ is a bounded linear isomorphism with bounded inverse.

Write $T(g,0)=(\alpha(g),r(g))$. The identity $(e,v)\ast(g,0)=(g,v)$ yields
\[T(g,v)=(\alpha(g),L(v)+r(g)+O(1)),\]
where the error is uniform in $g,v$. From $(g,0)\ast(e,v)=(g,gv)$ we get $L(gv)-\alpha(g)L(v)=O(1)$. Replacing $v$ by $nv$ and dividing by $n$ gives exact equivariance. Comparing products of $(g,0)$ and $(h,0)$ proves boundedness of $Lf-\alpha^*f'-\delta r$, which is precisely \eqref{class}.

Conversely, under \eqref{class} choose $r$ with this bounded difference. The map $T(g,v)=(\alpha(g),L(v)+r(g))$ is a coarse equivalence with bounded multiplicative defect, hence a coarse group isomorphism. For integer models pass to the real models, or round the second coordinate of $T(g,n)$.
\end{proof}
\begin{example}
By \eqref{exact}, the invariant $[f]\in H^2_{\mathrm{crs}}(\boldsymbol{G}_{\min};\boldsymbol{R})$ includes both the ordinary part $H^2/\im\comp^2$ and the associator class $[\delta f]_b$. The latter alone need not classify the extensions. For $G=\Z^2$, $f((p,q),(r,s))=ps$ gives the integer Heisenberg group, whereas $f'=0$ gives $\Z^3$, both with vertical structure. Both associator classes vanish, but the first is not coarsely commutative: the distance between the two products is $|ps-rq|$, which is unbounded. The second is commutative.
\end{example}

\begin{example}\label{ex:continuum}
For $G=F_d$ with $2\leq d<\infty$ and for $G$ the fundamental group of a closed orientable surface of genus at least two, the integer central models are classified by the orbits of $H_b^3(G,\R)$ under $\R^\times$ and $\Aut(G)$. In each case there are continuum many pairwise nonisomorphic nonrealizable such models.
\end{example}
\begin{proof}
For $G=F_d$, $H^2(G,\R)=H^3(G,\R)=0$ (\cite[Corollary~1.6.23]{Loh}), so \eqref{exact} gives $H^2_{\mathrm{crs}}(\boldsymbol{G}_{\min};\boldsymbol{R})\cong H_b^3(G,\R)$. Farré \cite[Theorem~1.5, Corollary~1.6]{Farre} constructs a continuum-sized linearly independent family of nonzero volume classes in $H_b^3(F_2,\R)$. The epimorphism $F_d\twoheadrightarrow F_2$ sending the first two free generators to those of $F_2$ and the remaining generators to the identity admits a homomorphic section. Its pullback on bounded cohomology is therefore injective and carries this family to a linearly independent family in $H_b^3(F_d,\R)$. Distinct lines from the resulting family can meet a given automorphism orbit only countably often since $\Aut(F_d)$ is countable. The classification follows from Theorem~\ref{th:class}; nonrealizability follows from Theorem~\ref{th:pull}, since the identity of $F_d$ is a free presentation.

For a closed orientable hyperbolic surface $\Sigma_g$, asphericity identifies $H^*(G,\R)$ with $H^*(\Sigma_g;\R)$ (\cite[\S1.3]{Frigerio}). In particular, $H^3(G,\R)=0$ and $H^2(G,\R)\cong\R$. The latter is generated by the comparison image of the bounded oriented-area cocycle of geodesic triangles: its pairing with the fundamental class is the area of the surface (cf.~\cite[Theorem~7.4 and Chapter~8]{Frigerio}). Thus again $H^2_{\mathrm{crs}}(\boldsymbol{G}_{\min};\boldsymbol{R})\cong H_b^3(G,\R)$. The epimorphism $G\twoheadrightarrow F_2$ splits (map two of the standard generators to the free generators and kill the corresponding partners). Its pullback therefore maps the given family to a linearly independent family. The corresponding models are nonrealizable by Proposition~\ref{prop:extensionpullback}, since they are pulled back from nonrealizable models on $F_2$ along an epimorphism. Countability of $\Aut(G)$ gives the same orbit count as above. There are at most continuum many integer cochains on a countable group.
\end{proof}

\begin{samepage}
\begin{acknowledgements}
I am deeply grateful to Denis Tereshkin for our conversations, which have profoundly shaped my view of mathematics and played a major role in the development of this article.
\end{acknowledgements}
\end{samepage}

\phantomsection

\end{document}